\documentclass[11pt,a4paper]{article}
\usepackage[T1]{fontenc}
\usepackage{amsmath,amssymb,amsthm,mathtools}
\usepackage{lmodern,graphicx}
\newcommand{\wideflowhat}[1]{%
 \mathord{\vbox{\offinterlineskip
    \setbox0=\hbox{$\displaystyle #1$}%
    \hbox to \wd0{\hfil\resizebox{.93\wd0}{2.3ex}{$\widehat{\hbox to 28pt{\hfil}}$}\hfil}%
    \kern-1.17ex\box0}}}
\usepackage{microtype}
\usepackage[width=171mm,hcentering,top=19mm,bottom=26.5mm,footskip=11mm]{geometry}
\usepackage{titlesec,indentfirst,needspace}
\usepackage[unicode,hidelinks,bookmarksnumbered=true,hyperfootnotes=false]{hyperref}
\usepackage{bookmark}
\bookmarksetup{numbered,open,openlevel=1}
\hypersetup{pdftitle={A randomized low-regularity integrator for the cubic NLS with white-noise dispersion},
 pdfauthor={Bing Li, Yifei Wu, Fangyan Yao},
 pdfsubject={Numerical analysis of stochastic partial differential equations},
 pdfkeywords={Schr\"odinger equation, white-noise dispersion, randomized quadrature, low regularity}}
\ifdefined\pdfgentounicode
  \input{glyphtounicode}
\fi

\titleformat{\section}[block]{\normalfont\Large\bfseries\raggedright}
  {\thesection}{0.8em}{}
\titleformat{\subsection}[block]{\normalfont\large\bfseries\raggedright}
  {\thesubsection}{0.75em}{}
\titlespacing{\section}{0pt}{17pt plus 3pt minus 2pt}{10pt}
\titlespacing{\subsection}{0pt}{13pt plus 3pt minus 2pt}{7pt}

\numberwithin{equation}{section}
\newtheoremstyle{result}{10pt plus 3pt minus 2pt}{8pt plus 2pt minus 2pt}
  {\itshape}{}{\bfseries}{.}{0.5em}{}
\theoremstyle{result}
\newtheorem{theorem}{Theorem}[section]
\newtheorem{lemma}[theorem]{Lemma}
\newtheorem{proposition}[theorem]{Proposition}
\newtheoremstyle{note}{9pt plus 2pt}{7pt}{\normalfont}{}{\bfseries}{.}{0.5em}{}
\theoremstyle{note}
\newtheorem{remark}[theorem]{Remark}
\newcommand{\E}{\mathbb E}
\newcommand{\T}{\mathbb T}
\newcommand{\R}{\mathbb R}
\newcommand{\Z}{\mathbb Z}
\newcommand{\F}{\mathcal F}
\newcommand{\G}{\mathcal G}
\newcommand{\M}{\mathcal M}
\newcommand{\dd}{\,\mathrm{d}}
\newcommand{\iu}{\mathrm{i}}
\newcommand{\la}[1]{\langle #1\rangle}
\newcommand{\wh}{\widehat}

\title{A randomized low-regularity integrator\\
for the cubic NLS with white-noise dispersion}
\author{Bing Li\hspace{2.5em}Yifei Wu\hspace{2.5em}Fangyan Yao}
\date{}
\makeatletter
\renewcommand{\maketitle}{%
  \thispagestyle{plain}
  \vspace*{42pt}
  \begingroup\centering
    {\fontsize{17.28}{21.5}\selectfont\noindent\@title\par}
    \ifx\@author\@empty\else
      \vspace{22pt}
      {\large\begin{tabular}[t]{c}\@author\end{tabular}\par}
    \fi
  \endgroup\@thanks\vspace{36pt}}
\makeatother
\renewenvironment{abstract}
  {\begingroup\normalsize\noindent\textbf{Abstract.}\enspace\ignorespaces}
  {\par\endgroup}

\newcommand{\frqsum}{\sum_{\substack{k_1+k_2+k_3=k\\ |k|_\infty,\,|k_j|_\infty\le N}}}
\newcommand{\fourprod}{\wh{\bar u}(t_n,k_1)\wh u(t_n,k_2)\wh u(t_n,k_3)}
\newcommand{\allphase}{\Phi}
\newcommand{\fullphase}[1]{e^{\iu W_n(#1)\allphase}}
\newcommand{\mainphase}[1]{e^{2\iu |k_1|^2W_n(#1)}}
\newcommand{\remPh}[1]{\Bigl[\fullphase{#1}-\mainphase{#1}\Bigr]}
\newcommand{\mainint}{\int_0^h \mainphase{r}\dd r}
\newcommand{\onedraw}[1]{\mainphase{\eta_{n,k_1,#1}}}

\begin{document}
\setlength{\abovedisplayskip}{6.5pt plus 3.5pt minus 2pt}
\setlength{\belowdisplayskip}{6.5pt plus 3.5pt minus 2pt}
\setlength{\abovedisplayshortskip}{2.5pt plus 2.5pt}
\setlength{\belowdisplayshortskip}{6pt plus 3pt minus 2pt}
\setlength{\jot}{3.5pt}
\maketitle

\begin{abstract}
We prove first-order strong convergence in time of an explicit,
fully discrete randomized integrator for the cubic nonlinear
Schr\"odinger equation with white-noise dispersion on $\T^d$.
For deterministic initial data $u_0\in H^s(\T^d)$, with $s=1$ if
$d=1$ and $s>d/2$ if $d\geq2$, we obtain the error~bound
\[
 \left(\E\max_{0\le n\le M}\|u(t_n)-u_N^n\|_{L^2}^2\right)^{1/2}
 \le C(h+N^{-s})
\]
on a short deterministic time interval. The expectation is taken over
both the Brownian motion and the random sampling times. The time
step $h$ and the Fourier cutoff $N$ can be chosen independently.

The method is based on a decomposition of the cubic phase into a term
depending only on the frequency of $\bar u$ and a sum of cross terms. For $s<2$, we average the oscillatory
factor associated with the first term over a frequency-dependent number
of independent random times to avoid a loss of two spatial derivatives.
For the remainder of the cubic interaction, all Fourier modes share
a single random time per step. Here the second-order spatial derivatives
cancel, and we use fourth-moment estimates for the gradient to bound
the quadrature error. With fast Fourier transforms, each step costs
$O(N^d\log(2+N))$ operations, including the cost of sampling the Brownian path.
\end{abstract}

\medskip
{\small\noindent\textbf{Keywords.}\enspace
Nonlinear Schr\"odinger equation, white-noise dispersion, low-regularity integrator,
randomized quadrature, fast Fourier transform.\par
\noindent\textbf{Mathematics Subject Classification (2020).}\enspace
Primary 65M12, 65M15, 60H35. Secondary 35Q55.\par}

\section{Introduction}\label{sec:intro}

We consider the cubic nonlinear Schr\"odinger equation (NLS) with
white-noise dispersion
\begin{equation}\label{eq:nls}
 \mathrm du=\iu\Delta u\circ\mathrm dB_t+\iu\lambda |u|^2u\dd t,
 \qquad u(0)=u_0,\qquad x\in\T^d .
\end{equation}
Here $\T^d=(\R/2\pi\Z)^d$, $\lambda\in\R$, and $(B_t)_{t\ge0}$ is
a standard real-valued Brownian motion. The symbol~$\circ$ denotes
Stratonovich integration.

The NLS with white-noise dispersion arises as a scaling limit of models
for pulse propagation in optical fibers with random dispersion. On $\R$,
de Bouard and Debussche~\cite{dBD} justified this limit and proved
well-posedness using stochastic Strichartz estimates. Debussche and
Tsutsumi~\cite{DT} refined these estimates for the quintic equation. For the
cubic equation on $\T$, Chouk and Gubinelli~\cite{CG} established global
well-posedness in $H^s(\T)$, $s\geq0$, for almost every Brownian path.
Stewart~\cite{Stewart} gave an alternative proof in $L^2(\T)$ using
stochastic Strichartz estimates and showed that the resulting solutions
coincide with those of~\cite{CG}. For $d\geq2$, the results of
Tanaka~\cite{Tanaka} and Robert~\cite{Robert} yield local well-posedness in
$H^s(\T^d)$, $s>d/2-1$, for almost every Brownian path, with path-dependent
estimates.

For the NLS with white-noise dispersion, several numerical methods achieve
first-order convergence under additional regularity assumptions. For the
cubic and quintic NLS on $\R$, Cui et~al.~\cite{CHLZ} proved first-order
convergence in probability at each time level in $H^\sigma$, $\sigma>1/2$,
assuming $H^{\sigma+10}$ initial data for the midpoint scheme and
$H^{\sigma+4}$ initial data for Lie splitting. Cohen and Dujardin~\cite{CD}
obtained the same rate for the maximum $H^\sigma(\R^d)$ error of an
exponential integrator over the time grid, assuming $\sigma>d/2$ and a unique
adapted solution with paths almost surely in $C([0,T];H^{\sigma+4})$. Both
studies established first-order mean-square convergence for the corresponding
truncated equations, uniformly in the time index. For results on
Crank--Nicolson and splitting schemes, see~\cite{BDD,BC,Marty06,Marty21}.

For the deterministic NLS, Ostermann and Schratz~\cite{OS} reduced the
loss of derivatives by splitting the cubic phase and integrating one
oscillatory factor exactly. They proved first-order convergence of their
exponential-type integrator in $H^\sigma$, $\sigma>d/2$, for solutions
bounded in $H^{\sigma+1}$. In one dimension, Wu and Yao~\cite{WY} obtained
first-order convergence in $H^\sigma(\T)$ without loss of regularity for
$\sigma>3/2$. For less regular initial data $u_0\in H^1(\T)$, Li and Wu~\cite{LW} proved an
$L^2(\T)$ error bound of order $h\sqrt{\log(1/h)}+N^{-1}$ for a fully
discrete scheme. For further results,
see~\cite{BBD,JORS,ORS22,ORS23,OWY,OY,Ruff} and the references therein.

With white-noise dispersion, the cubic phase can still be split as
in~\cite{OS}, but the oscillatory factors now depend on the Brownian path
within each time step. In one dimension, Cui and Maierhofer~\cite{CM}
constructed a resonance-based integrator using a piecewise linear Wong--Zakai
approximation of the Brownian motion. Under their smallness and truncation
assumptions, they obtained a mean-square error estimate in $H^\sigma(\T)$,
$\sigma\in\mathbb N$, for the original equation, with a first-order time discretization term for
initial data in $H^{\sigma+3}(\T)$.

An alternative is to approximate the oscillatory integrals by randomized
quadrature~\cite{KW17,KW19}. Hofmanov\'a, Kn\"oller and Schratz~\cite{HKS}
used this approach to construct an exponential integrator for the NLS with
modulated dispersion. They assumed that $u\in C([0,T];H^{\sigma+2})$ with
$\sigma>d/2$. For almost every Brownian path, their analysis yields a
bound of order $h^{1-\varepsilon}$, $0<\varepsilon<1/2$, for the root mean
square of the maximum $H^\sigma$ error over the time grid. Here the
expectation is taken over the sampling times. In a remark, the authors
noted that It\^o's isometry and the independence of Brownian increments
can be used to obtain first-order convergence.

Our aim is to establish first-order strong convergence in time at lower
spatial regularity. For a fully discrete approximation of \eqref{eq:nls},
we estimate the maximum $L^2$ error over the time grid in mean square
with respect to both the Brownian motion and the random sampling times.

For $H^1$ initial data in one dimension and $H^s$ initial data with
$s>d/2$ in higher dimensions, two difficulties arise. First, for a
fixed triple of Fourier modes, the oscillatory factor in the cubic
interaction varies by $O(h^{1/2})$ in root mean square over a time step
of length $h$ due to the Brownian increments. This gives a local
quadrature error bound of order $h^{3/2}$. Summing these bounds over
$T/h$ time steps yields only a half-order error bound.
Second, the constant in the local quadrature error bound depends on
the Fourier modes through the cubic phase. Since the phase is quadratic
in the frequency of $\bar u$, a direct $L^2$ estimate would require two
spatial derivatives of $\bar u$, which need not be available.

\subsection{Main results}\label{sec:main-results}

To control the accumulation of local errors, we use unbiased randomized
quadrature in time. Our main idea is to reduce the variance of the
quadrature error associated with the conjugate factor $\bar u$ by using
a frequency-dependent number of samples. This allows us to lower the
spatial regularity required of the solution.

We now introduce the proposed randomized integrator. Let $P_N$ be
the Fourier projection onto the modes $|k|_\infty\le N$. We write
\[
 S(a)=e^{\iu a\Delta},\qquad F(u)=|u|^2u,\qquad
 \la{k}=(1+|k|^2)^{1/2}.
\]
Set $h=T/M$ and $t_n=nh$, $0\le n\le M$. For $0\le n<M$, let
\[
 W_n(r)=B_{t_n+r}-B_{t_n},\qquad 0\le r\le h .
\]
For each nonzero Fourier mode $k$ of $\bar u$, we denote by $m_k$ the
number of additional samples used per time step to compute the correction. For
$|k|_\infty\le N$, we set
\begin{equation}\label{eq:mk}
 m_k=
 \begin{cases}
 \displaystyle\left\lceil
   \frac{h}{(h+N^{-s})^2\la{k}^{2s}}
 \right\rceil, & k\ne0,\quad s<2,\\[8pt]
 1, & k=0\ \text{or}\ s\ge2,
 \end{cases}
\end{equation}
where $\lceil\cdot\rceil$ denotes the ceiling function. At each step $n$, we draw a random time $\eta_n$ and $m_k$ additional
random times $\eta_{n,k,\ell}$, $1\le\ell\le m_k$, for each pair
$\{k,-k\}$ with $0<|k|_\infty\le N$.
All draws are mutually independent, uniformly distributed on $[0,h]$
and independent of the Brownian motion. The two modes $k$ and $-k$
share the same sampling~times,~i.e.,
\[
 \eta_{n,-k,\ell}=\eta_{n,k,\ell},\qquad 1\le\ell\le m_k .
\]
For the zero mode, we adopt the convention $m_0=1$ and $\eta_{n,0,1}=0$.

The correction term involves a Fourier multiplier $T_n$ acting on
the conjugate factor. For $f\in P_NL^2$, we define
\begin{equation}\label{eq:T}
 \wh{T_nf}(k)=
 \left(\frac1{m_k}\sum_{\ell=1}^{m_k}
 e^{2\iu |k|^2 W_n(\eta_{n,k,\ell})}
      -e^{2\iu |k|^2 W_n(\eta_n)}\right)\wh f(k),
 \qquad |k|_\infty\le N .
\end{equation}
Starting from $u_N^0=P_Nu_0$, we compute $u_N^{n+1}$ for $0\le n<M$ by
\begin{equation}\label{eq:step}
  u_N^{n+1}=S(W_n(h))P_N\Big[ u_N^n
 +\iu\lambda h S(-W_n(\eta_n))F\big(S(W_n(\eta_n))u_N^n\big)
 +\iu\lambda h (u_N^n)^2 T_n\overline{u_N^n}\Big].
\end{equation}
Our main result is the following theorem.

\begin{theorem}[First-order strong convergence]\label{thm:main}
Let $\lambda\in\R$ and let $u_0\in H^s(\T^d)$ be deterministic, where
$s=1$ if $d=1$ and $s>d/2$ if $d\ge2$. Assume that \eqref{eq:nls} and
\eqref{eq:step} are driven by the same Brownian motion. Then there exists
a constant $c_{d,s}>0$ such that, whenever
\begin{equation}\label{eq:time}
 0<T\le \frac{c_{d,s}}{1+|\lambda|\|u_0\|_{H^s}^2},
\end{equation}
we have
\begin{equation}\label{eq:main}
 \left(\E\max_{0\le n\le M}\|u(t_n)-u_N^n\|_{L^2}^2\right)^{1/2}
 \le C(h+N^{-s})
\end{equation}
for all positive integers $M$ and $N$. The constant $C$ depends only
on $d,s,\lambda,T$ and $\|u_0\|_{H^s}$. The expectation is taken over
both the Brownian motion and the random sampling times.
\end{theorem}

\begin{proposition}[Computational complexity]\label{prop:cost}
Let $d$ and $s$ be as in Theorem~\ref{thm:main}. Each step of
\eqref{eq:step} can be implemented using five fast Fourier transforms
(FFTs) and $O(N^d)$ jointly sampled values of the same Brownian
motion. For fixed $d$, the total cost per step, including sampling
and sorting, is $O(N^d\log(2+N))$ operations.
\end{proposition}

\begin{remark}
Hofmanov\'a, Kn\"oller and Schratz~\cite{HKS} obtained an $H^\sigma$ error bound
of order $h^{1-\varepsilon}$ for almost every Brownian path, assuming
$H^{\sigma+2}$ regularity of the solution with $\sigma>d/2$. They also
pointed out that It\^o's isometry and the independence of Brownian increments
could be used to obtain first-order convergence. Our main result establishes
first-order strong convergence in $L^2$ under lower regularity assumptions on
the initial data, namely $H^1$ in one dimension and $H^s$ with $s>d/2$ in
higher dimensions. We achieve this reduction in regularity by combining
frequency-dependent sampling with fourth-moment estimates for the gradient.
Each time step requires five FFTs and costs
$O(N^d\log(2+N))$ operations~in~total.
\end{remark}

\begingroup
\setlength{\abovedisplayskip}{6.5pt plus 3pt minus 2pt}
\setlength{\belowdisplayskip}{6.5pt plus 3pt minus 2pt}
\setlength{\abovedisplayshortskip}{4.5pt plus 2pt}
\setlength{\belowdisplayshortskip}{6pt plus 2pt minus 1pt}
\setlength{\parskip}{0.1pt plus 1pt minus 0.5pt}
\subsection{Main ideas of the proof}\label{sec:ideas}

In Duhamel's formula, we first approximate $u(t_n+r)$ by its linear evolution
$S(W_n(r))u(t_n)$ and then truncate the Fourier series. The $L^2$ norms of the
resulting local errors $R_1^n$ and $R_2^n$ are bounded by $Ch^2$ and $ChN^{-s}$,
respectively. We can therefore sum these bounds directly. The main task is to
estimate the randomized quadrature error for the integral
\[
 \int_0^h S(-W_n(r))P_NF(S(W_n(r))w)\,\mathrm{d}r,
\]
where $w=P_Nu(t_n)$.

We expand the integrand in a Fourier series. Let $k=k_1+k_2+k_3$, where $k_1$ is
the frequency of the conjugate factor $\overline{w}$. The corresponding
oscillatory factor is $e^{\iu W_n(r)\Phi}$, where
\[
 \Phi=|k|^2+|k_1|^2-|k_2|^2-|k_3|^2
 =2|k_1|^2+2k_1\cdot k_2+2k_1\cdot k_3+2k_2\cdot k_3.
\]

In the quadrature error estimate, $2|k_1|^2$ corresponds to a second spatial
derivative of the conjugate factor. Each cross term corresponds to two first-order
spatial derivatives acting on different factors. We therefore write
$e^{\iu W_n(r)\Phi}$ as the sum of
\[
 e^{2\iu |k_1|^2W_n(r)}\qquad\text{and}\qquad e^{\iu W_n(r)\Phi}-e^{2\iu |k_1|^2W_n(r)}.
\]

For the first term, we choose the sample size $m_{k_1}$ according to the frequency
$k_1$ and take the sample mean. For the second term, all Fourier modes share a
single random sampling time $\eta_n$. After removing the linear evolution, we
denote the two quadrature errors by $R_3^n$ and $R_4^n$, respectively.

\Needspace*{7\baselineskip}
For a fixed Brownian path, both randomized quadrature rules are unbiased, and
samples drawn at different time steps are independent. Thus
$(R_3^n+R_4^n)_{n=0}^{M-1}$ is a martingale difference sequence. By Doob's maximal
inequality and the orthogonality of martingale differences, we obtain
\[
 \mathbb{E}\max_{0\leq m\leq M}\left\|\sum_{n=0}^{m-1}(R_3^n+R_4^n)\right\|_{L^2}^2
 \lesssim\sum_{n=0}^{M-1}\bigl(\mathbb{E}\|R_3^n\|_{L^2}^2+\mathbb{E}\|R_4^n\|_{L^2}^2\bigr).
\]

If we summed the norms of the local quadrature errors directly, the
Cauchy--Schwarz inequality would introduce an extra factor of $\sqrt{M}$. The key
is therefore to show that the right-hand side is $O((h+N^{-s})^2)$ under the
regularity assumptions of Theorem~\ref{thm:main}. We now outline the estimates for
the two errors.

\smallskip
\emph{1.~Choice of $m_k$.}
To estimate $R_3^n$, consider a nonzero Fourier mode $k$ of the conjugate factor
$\overline{w}$. Suppose we use a single sample to approximate the oscillatory
integral
\[
 \int_0^h e^{2\iu |k|^2W_n(r)}\,\mathrm{d}r.
\]
Since $\mathbb{E}|W_n(r)|^2=r$, the second moment of the quadrature error is at
most $Ch^3|k|^4$. Using this estimate directly would require
a bound on $\|w\|_{H^2}$.

For $s<2$, we use the sample mean to reduce the variance of the quadrature error.
For a fixed Brownian path, this variance is at most $h^2/m_k$ when we use $m_k$
independent samples. To obtain the one-step error bound
\[
 \mathbb{E}\|R_3^n\|_{L^2}^2\lesssim h(h+N^{-s})^2
\]
using only the $H^s$ norm of $w$, we choose $m_k$ in \eqref{eq:mk} to be the
smallest positive integer satisfying
\[
 \frac{h^2}{m_k}\leq h(h+N^{-s})^2\langle k\rangle^{2s},\qquad 0<|k|_\infty\leq N.
\]
This choice also keeps the total number of samples per time step at $O(N^d)$.

\smallskip
\emph{2.~Cancellation of second-order derivatives and fourth-moment estimates.}
For the difference of the two oscillatory factors, all Fourier modes share the
same sampling time $\eta_n$. This allows us to estimate $R_4^n$ in physical space.
We interpolate linearly between the two phases using
$2|k_1|^2+\theta(\Phi-2|k_1|^2)$ for $0\leq\theta\leq1$. Differentiating the
resulting exponential with respect to $\theta$ gives a factor of
$\iu W_n(r)(\Phi-2|k_1|^2)$. Since $\Phi-2|k_1|^2$ contains only cross terms, all
second-order spatial derivatives cancel. In each remaining term, the two
first-order spatial derivatives act on different factors.

To estimate the product of the two first derivatives in $L^2$, we bound
each derivative in $L^4$. However, for $d\leq3$, the regularity assumptions
of Theorem~\ref{thm:main} do not guarantee the embedding
$H^s\hookrightarrow W^{1,4}$.

To overcome this difficulty, we first use the Gaussian distribution of $B_t$ to
prove a fourth-moment estimate for the linear Schr\"odinger flow $S(a+B_t)f$.
Using Duhamel's formula and the independence of Brownian increments, we then show
that for some $0<\beta<1/2$,
\[
 \sup_{a\in\mathbb{R}}\mathbb{E}\|S(a)\nabla P_Nu(t)\|_{L^4}^4\lesssim 1+t^{-\beta},\qquad 0<t\leq T.
\]

For $n\geq1$, $W_n(r)$ is independent of $w$. Conditioning on $W_n(r)$,
we can therefore apply the above estimate with $t=t_n$ and
$a=\theta W_n(r)$. Since the bound is uniform in $a$, we use
$\mathbb{E}|W_n(r)|^2=r$ to obtain
\[
 \mathbb{E}\|R_4^n\|_{L^2}^2\lesssim h^3(1+t_n^{-\beta}).
\]
Combining this bound with a separate estimate for the first step gives
$\sum_{n=0}^{M-1}\mathbb{E}\|R_4^n\|_{L^2}^2\lesssim h^2$.

Finally, we combine these error bounds with the $L^2$ stability estimate and apply
the discrete Gronwall inequality to obtain \eqref{eq:main}.

\medskip
The rest of this paper is structured as follows. Section~\ref{sec:notation}
introduces the notation and collects some preliminary estimates. In
Section~\ref{sec:method}, we derive the proposed method and prove
Proposition~\ref{prop:cost}. Sections~\ref{sec:tools} and~\ref{sec:bounds} give
fourth-moment estimates for the linear flow and a~priori bounds for the exact and
numerical solutions, respectively. Section~\ref{sec:global} completes the proof of
Theorem~\ref{thm:main}. Section~\ref{sec:numerical-experiments} presents numerical
experiments, and Section~\ref{sec:conclusion} concludes the paper.

\endgroup

\section{Preliminaries}\label{sec:notation}
\begingroup
\setlength{\abovedisplayskip}{8.5pt plus 2.5pt minus 2pt}
\setlength{\belowdisplayskip}{8.5pt plus 2.5pt minus 2pt}
\setlength{\abovedisplayshortskip}{4.5pt plus 2.5pt}
\setlength{\belowdisplayshortskip}{6.5pt plus 2.5pt minus 1pt}

In this section, we introduce the notation and recall some basic
estimates used in the analysis of the numerical method.

\subsection{Notation}

We write $X\lesssim Y$ if $X\le CY$. The constant $C$ may vary from
line to line. Unless otherwise stated, it may depend on $d,s,\lambda,T$
and $\|u_0\|_{H^s}$, but is independent of $h,N,n$ and the realization
of~the~random~variables.

We write $L^p=L^p(\T^d)$ and $H^s=H^s(\T^d)$ when the domain is clear.
For $f\in L^2(\T^d)$, we use the Fourier convention
\[
 \wh f(k)=\int_{\T^d}f(x)e^{-\iu k\cdot x}\dd x,\qquad
 f(x)=\sum_{k\in\Z^d}\wh f(k)e^{\iu k\cdot x}\quad\text{in }L^2.
\]
Here $\mathrm{d}x$ denotes normalized Lebesgue measure on $\T^d$.
By Parseval's identity,
\[
 \|f\|_{L^2}^2=\sum_{k\in\Z^d}|\wh f(k)|^2 .
\]
For $f,g\in L^2(\T^d)$, we also use
\[
 \wh{\bar f}(k)=\overline{\wh f(-k)},\qquad
 \wh{fg}(k)=\sum_{k_1+k_2=k}\wh f(k_1)\wh g(k_2).
\]

For $k\in\Z^d$, we denote by $|k|$ and $|k|_\infty$ its Euclidean and
maximum norms, respectively.
For $s\ge0$, we equip $H^s(\T^d)$ with the norm
\[
 \|f\|_{H^s}^2=\sum_{k\in\Z^d}\la{k}^{2s}|\wh f(k)|^2.
\]
For $s\ge0$ and $f\in H^s(\T^d)$, the Fourier projection $P_N$ satisfies
\[
 \|P_Nf\|_{H^s}\le\|f\|_{H^s}.
\]

\subsection{Technical lemmas}

We will use the following periodic version of the Kato--Ponce inequalities
(see~\cite{KP} for the original estimates and~\cite{BL,DLi} for the
endpoint cases).

\begin{lemma}\label{lem:basic}
The following estimates hold.
\setlength{\leftmargini}{4em}
\begin{enumerate}
\renewcommand{\labelenumi}{\textup{(\roman{enumi})}}
\setlength{\labelwidth}{1.5em}
\setlength{\labelsep}{0.5em}
\renewcommand{\makelabel}[1]{\makebox[\labelwidth][l]{#1}}
\setlength{\itemsep}{3pt}
\item If $s>d/2$ and $f,g\in H^s(\T^d)$, then
\[
 \|fg\|_{H^s}\lesssim\|f\|_{H^s}\|g\|_{H^s}.
\]
\item If $s\ge0$, $s_1>d/2$, $f\in H^{s+s_1}(\T^d)$ and
$g\in H^s(\T^d)$, then
\[
 \|fg\|_{H^s}\lesssim\|f\|_{H^{s+s_1}}\|g\|_{H^s}.
\]
\end{enumerate}
\end{lemma}

\Needspace*{7\baselineskip}
The periodic $L^4$ Strichartz estimate below follows from the decoupling
theorem of Bourgain and Demeter~\cite{BD}.

\begin{lemma}\label{lem:periodic}
Let $d\ge2$ and $\sigma_0>(d-2)/4$. Then for any $f\in H^{\sigma_0}(\T^d)$,
\[
 \|S(\cdot)f\|_{L^4([0,2\pi]\times\T^d)}
 \lesssim\|f\|_{H^{\sigma_0}} .
\]
The implicit constant depends only on $d$ and $\sigma_0$.
\end{lemma}

\Needspace*{6\baselineskip}
For the fourth-moment estimate in Section~\ref{sec:tools}, we need
the following mixed-norm version of Lemma~\ref{lem:periodic}.

\begin{lemma}\label{lem:mixed}
Let $d\ge2$ and $s>d/2$. There exists $q>4$, depending only on $d$ and
$s$, such that for any $f\in H^{s-1}(\T^d)$,
\[
 \|S(m)f\|_{L_m^qL_x^4}\lesssim\|f\|_{H^{s-1}},
\]
where $m\in[0,2\pi]$ and $x\in\T^d$.
\end{lemma}

\begin{proof}
By density, it suffices to consider trigonometric polynomials.
Let $4<q<\infty$ and set $\delta=\frac14-\frac1q$. For any
trigonometric polynomial $g$ in $m$, we define
\[
 \la{D_m}^{\delta}g(m)
 :=\sum_{\ell\in\Z}\la{\ell}^{\delta}\wh g(\ell)e^{\iu\ell m}.
\]
Minkowski's inequality and the periodic Sobolev embedding in $m$ give
\[
 \|S(m)f\|_{L_m^qL_x^4}
 \le \|S(m)f\|_{L_x^4L_m^q}
 \lesssim \|\la{D_m}^{\delta}S(m)f\|_{L_{m,x}^4}.
\]
To estimate the right-hand side, we use the identity
\[
 \la{D_m}^{\delta}e^{-\iu m|k|^2}
 =(1+|k|^4)^{\delta/2}e^{-\iu m|k|^2}.
\]
For $\sigma_0>(d-2)/4$, Lemma~\ref{lem:periodic} then yields
\begin{align*}
 \|\la{D_m}^{\delta}S(m)f\|_{L_{m,x}^4}
 &\lesssim
 \biggl(\sum_{k\in\Z^d}\la{k}^{2\sigma_0}(1+|k|^4)^\delta
                      |\wh f(k)|^2\biggr)^{1/2}\\
 &\le \biggl(\sum_{k\in\Z^d}\la{k}^{2\sigma_0+4\delta}
                      |\wh f(k)|^2\biggr)^{1/2}
 =\|f\|_{H^{\sigma_0+2\delta}} .
\end{align*}
Since $s-1>(d-2)/2\ge(d-2)/4$, we first choose
$(d-2)/4<\sigma_0<s-1$ and then take $q>4$ sufficiently close to $4$
so that $\sigma_0+2\delta\le s-1$.
The estimate now follows by density.
\end{proof}

\subsection{Probabilistic tools}
\setlength{\abovedisplayskip}{6.5pt plus 2.5pt minus 2pt}
\setlength{\belowdisplayskip}{6.5pt plus 2.5pt minus 2pt}
\setlength{\abovedisplayshortskip}{2.5pt plus 2.5pt}
\setlength{\belowdisplayshortskip}{4.5pt plus 2.5pt minus 1pt}

All random variables are defined on a common complete probability space
$(\Omega,\mathcal F,\mathbb P)$. We write $\E$ for expectation with
respect to $\mathbb P$. The notation $X\sim\mathcal N(\mu,\sigma^2)$
means that $X$ is normally distributed with mean $\mu$ and variance
$\sigma^2$. Similarly, $X\sim\mathcal U([a,b])$ means that $X$ is
uniformly distributed on $[a,b]$.
The completed natural filtration of $(B_t)_{t\ge0}$ is given by
\[
 \F_t=\overline{\sigma(B_r:0\le r\le t)},\qquad t\ge0 .
\]
For $0\le r<t$, the increment $B_t-B_r$ is independent of $\F_r$, and
\begin{equation}\label{eq:increment}
 B_t-B_r\sim\mathcal N(0,t-r),\qquad
 \E\big[|B_t-B_r|^2\mid\F_r\big]=t-r .
\end{equation}
For $t>0$, the density and the characteristic function of $B_t$ are given by
\begin{equation}\label{eq:gaussian}
 p_t(y)=\frac{1}{\sqrt{2\pi t}}e^{-y^2/(2t)},\qquad
 \E e^{-\iu\alpha B_t}=e^{-t\alpha^2/2},\qquad y,\alpha\in\R .
\end{equation}

Let $X$ be an integrable complex-valued or $L^2(\T^d)$-valued random
variable, and let $\mathcal H\subseteq\mathcal F$ be a sub-$\sigma$-algebra.
The conditional expectation $\E[X\mid\mathcal H]$ is the unique
$\mathcal H$-measurable integrable random variable, up to null sets, satisfying
\[
 \int_A \E[X\mid\mathcal H]\dd\mathbb P=\int_A X\dd\mathbb P,
 \qquad A\in\mathcal H .
\]

\Needspace*{7\baselineskip}
The two properties of conditional expectation stated below can be found
in~\cite{HNVW}.

\begin{lemma}\label{lem:conditional}
For integrable $X$ and $\sigma$-algebras
$\mathcal H_1\subseteq\mathcal H_2\subseteq\mathcal F$, we have
\begin{align*}
 \textup{(i)}\quad &\E\big[\E[X\mid\mathcal H_1]\big]=\E X
 &&\text{(law of total expectation)},\\
 \textup{(ii)}\quad &\E\big[\E[X\mid\mathcal H_2]\mid\mathcal H_1\big]
 =\E[X\mid\mathcal H_1]
 &&\text{(tower property)}.
\end{align*}
\end{lemma}

The following lemma gives a mean-square error bound for randomized quadrature
based on a single uniform sample.

\begin{lemma}\label{lem:quad}
Let $H$ be a real or complex Hilbert space. Let $h>0$ and
$\eta\sim\mathcal U([0,h])$. Then, for any $g\in L^2(0,h;H)$, we have
\[
 \E\left\|\int_0^h g(r)\dd r-hg(\eta)\right\|_H^2
 \le h\int_0^h\|g(r)\|_H^2\dd r .
\]
\end{lemma}

\begin{proof}
Since $\eta\sim\mathcal U([0,h])$, we have
\begin{equation}\label{eq:unbiased}
 h\E[g(\eta)]=\int_0^h g(r)\dd r .
\end{equation}
Expanding the square and using \eqref{eq:unbiased}, we obtain
\begin{align*}
 \E\left\|\int_0^h g(r)\dd r-hg(\eta)\right\|_H^2
 &=h^2\E\|g(\eta)\|_H^2
   -\left\|\int_0^h g(r)\dd r\right\|_H^2\\
 &=h\int_0^h\|g(r)\|_H^2\dd r
   -\left\|\int_0^h g(r)\dd r\right\|_H^2\\
 &\le h\int_0^h\|g(r)\|_H^2\dd r .
\end{align*}
\nopagebreak[4]This proves the desired estimate.
\end{proof}

\needspace{7\baselineskip}
Doob's maximal inequality~\cite{HNVW} takes the following form for
$L^2(\T^d)$-valued martingales.

\begin{lemma}\label{lem:doob}
Let $(\M_m)_{m=0}^M$ be a square-integrable $L^2(\T^d)$-valued
martingale with respect to a filtration $(\mathcal H_m)_{m=0}^M$. Then
\[
 \E\max_{0\le m\le M}\|\M_m\|_{L^2}^2
 \le4\E\|\M_M\|_{L^2}^2 .
\]
\end{lemma}

\endgroup
\section{Derivation and computational cost of the method}\label{sec:method}

In this section, we derive the scheme \eqref{eq:step} and prove
Proposition~\ref{prop:cost}. We start from Duhamel's formula for \eqref{eq:nls},
\begin{equation}\label{eq:mild}
 u(t)=S(B_t)u_0+\iu\lambda\int_0^t S(B_t-B_r)F(u(r))\dd r .
\end{equation}
Set $v(t)=S(-B_t)u(t)$. Multiplying \eqref{eq:mild} by $S(-B_t)$
and differentiating the resulting time integral, we~obtain
\begin{equation}\label{eq:v}
 \partial_t v(t)=\iu\lambda S(-B_t)F(S(B_t)v(t)),\qquad v(0)=u_0 .
\end{equation}

Integrating \eqref{eq:v} over
$[t_n,t_{n+1}]$ gives
\[
 v(t_{n+1})=v(t_n)+\iu\lambda\int_0^h
 S(-B_{t_n+r})F\big(S(B_{t_n+r})v(t_n+r)\big)\dd r .
\]
We first use the approximation $v(t_n+r)\approx v(t_n)$ for $0\le r\le h$.
For the spatial discretization, let $u_N(t)=P_Nu(t)$. In the integral,
we replace $v(t_n)$ by $P_Nv(t_n)$ and apply $P_N$ to the nonlinear
term. This gives
\begin{align}
 v(t_{n+1})
 &=v(t_n)+\iu\lambda\int_0^h
 S(-B_{t_n+r})P_NF(S(B_{t_n+r})P_Nv(t_n))\dd r+R_1^n+R_2^n\notag\\
 &=v(t_n)+S(-B_{t_n})I_1(t_n)+R_1^n+R_2^n ,\label{eq:freeze}
\end{align}
where
\begin{align}
 &I_1(t_n)=\iu\lambda\int_0^h
 S(-W_n(r))P_NF(S(W_n(r))u_N(t_n))\dd r,\label{eq:I1}\\
 &R_1^n=\iu\lambda\int_0^h S(-B_{t_n+r})
 \big[F(u(t_n+r))-F(S(W_n(r))u(t_n))\big]\dd r,\label{eq:R1}\\
 &R_2^n=\iu\lambda\int_0^h S(-B_{t_n+r})
 \big[F(S(W_n(r))u(t_n))-P_NF(S(W_n(r))u_N(t_n))\big]\dd r .
 \label{eq:R2}
\end{align}
Here we have used $S(B_{t_n+r})P_Nv(t_n)=S(W_n(r))u_N(t_n)$.

Taking the Fourier transform of \eqref{eq:I1}, we obtain
\begin{align*}
 \wh I_1(t_n,k)
 &=\iu\lambda\frqsum\fourprod
 \int_0^h \fullphase{r}\dd r .
\end{align*}
Here $\Phi$ is the phase introduced in Section~\ref{sec:ideas}.
We add and subtract $\mainphase{r}$ in~the~integrand~to~obtain
\[
 \wh I_1(t_n,k)=\wh I_{11}(t_n,k)+\wh I_{12}(t_n,k),
\]
where
\begin{align}
 \wh I_{11}(t_n,k)
 &=\iu\lambda\frqsum\fourprod\mainint,\label{eq:I11}\\
 \wh I_{12}(t_n,k)
 &=\iu\lambda\frqsum\fourprod
 \int_0^h\remPh{r}\dd r .\label{eq:I12}
\end{align}

\begingroup\postdisplaypenalty=10000
For the integral in \eqref{eq:I11}, we use the approximation
\[
 \mainint
 \ \approx\ \frac{h}{m_{k_1}}\sum_{\ell=1}^{m_{k_1}}\onedraw{\ell}.
\]
\endgroup
For $k_1=0$, the exponential is identically one, so both sides equal $h$.
The resulting error in \eqref{eq:freeze} is
\begin{align}
 \wh{R_3^n}(k)
 &=e^{\iu B_{t_n}|k|^2}\biggl\{\wh I_{11}(t_n,k)
 -\iu\lambda h\frqsum\fourprod\notag\\[-1pt]
 &\hspace{30mm}{}\times\frac{1}{m_{k_1}}
   \sum_{\ell=1}^{m_{k_1}}\onedraw{\ell}\biggr\}.\label{eq:res3}
\end{align}

For \eqref{eq:I12}, we use the same sampling time $\eta_n$ for all
Fourier modes. The corresponding error~in~\eqref{eq:freeze}~is
\begin{align}
 \wh{R_4^n}(k)
 &=e^{\iu B_{t_n}|k|^2}\biggl\{\wh I_{12}(t_n,k)
 -\iu\lambda h\frqsum\fourprod\notag\\[-1pt]
 &\hspace{30mm}{}\times\remPh{\eta_n}\biggr\}.\label{eq:R4}
\end{align}

We now return to the term $S(-B_{t_n})I_1(t_n)$ in \eqref{eq:freeze}.
Since $\wh I_1(t_n,k)=\wh I_{11}(t_n,k)+\wh I_{12}(t_n,k)$, we have
\[
 \wideflowhat{S(-B_{t_n})I_1(t_n)}(k)
 =e^{\iu B_{t_n}|k|^2}
 \big(\wh I_{11}(t_n,k)+\wh I_{12}(t_n,k)\big).
\]

Combining \eqref{eq:res3} and \eqref{eq:R4} with the definition of $T_n$
in \eqref{eq:T}, we obtain
\begin{align*}
 &\wideflowhat{S(-B_{t_n})I_1(t_n)}(k)\\
 &=\iu\lambda h e^{\iu B_{t_n}|k|^2}
   \frqsum\fourprod\,\fullphase{\eta_n}\\
 &\quad+\iu\lambda h e^{\iu B_{t_n}|k|^2}
   \frqsum\wideflowhat{T_n\overline{u_N(t_n)}}(k_1)
   \wh u(t_n,k_2)\wh u(t_n,k_3)\\
 &\quad+\wh{R_3^n}(k)+\wh{R_4^n}(k).
\end{align*}
Taking the inverse Fourier transform and using
$B_{t_n}+W_n(\eta_n)=B_{t_n+\eta_n}$, we obtain
\begin{align*}
 S(-B_{t_n})I_1(t_n)
 ={}&\iu\lambda h S(-B_{t_n+\eta_n})P_NF(S(W_n(\eta_n))u_N(t_n))\\
 &+\iu\lambda h S(-B_{t_n})P_N\big(u_N(t_n)^2T_n\overline{u_N(t_n)}\big)\\
 &+R_3^n+R_4^n .
\end{align*}
Substituting this into \eqref{eq:freeze} yields
\begin{align*}
 v(t_{n+1})=v(t_n)
 &+\iu\lambda h S(-B_{t_n+\eta_n})P_NF(S(W_n(\eta_n))u_N(t_n))\\
 &+\iu\lambda h S(-B_{t_n})P_N\big(u_N(t_n)^2T_n\overline{u_N(t_n)}\big)\\
 &+R_1^n+R_2^n+R_3^n+R_4^n .
\end{align*}

Set $v_N^0=P_Nu_0$ and $u_N^n=S(B_{t_n})v_N^n$. Omitting the local
errors $R_1^n,R_2^n,R_3^n,R_4^n$ and replacing $v(t_n)$ and $u_N(t_n)$ by $v_N^n$ and
$u_N^n$, respectively, we obtain
\begin{equation}\label{eq:vnum}
 v_N^{n+1}=v_N^n
 +\iu\lambda h S(-B_{t_n+\eta_n})P_NF(S(W_n(\eta_n))u_N^n)
 +\iu\lambda h S(-B_{t_n})P_N\big((u_N^n)^2T_n\overline{u_N^n}\big).
\end{equation}
Multiplying \eqref{eq:vnum} by $S(B_{t_{n+1}})$ and using
$P_Nu_N^n=u_N^n$ yields \eqref{eq:step} with $u_N^0=P_Nu_0$.

\Needspace*{6\baselineskip}
We now analyze the computational cost of the scheme \eqref{eq:step}.

\begin{proof}[Proof of Proposition~\ref{prop:cost}]
For $s<2$, we have $2s>d$ and $s\le d$. By \eqref{eq:mk} and
$\lceil x\rceil\le 1+x$, we~obtain
\begin{align*}
 \sum_{0<|k|_\infty\le N}m_k
 &\le (2N+1)^d-1+\frac{h}{(h+N^{-s})^2}
                  \sum_{0<|k|_\infty\le N}\la{k}^{-2s}\\
 &\lesssim N^d+\frac{h}{(h+N^{-s})^2}\\
 &\lesssim N^d+N^s\lesssim N^d ,
\end{align*}
since $(h+N^{-s})^2\ge4hN^{-s}$. For $s\ge2$, $m_k=1$.
As $k$ and $-k$ share their samples, the number of independent draws
from $\mathcal U([0,h])$ per step is
\[
 1+\tfrac12\sum_{0<|k|_\infty\le N}m_k=O(N^d).
\]
Sorting the sampling times together with $0$ and $h$ costs
$O(N^d\log(2+N))$ operations. Given these times, the successive
Brownian increments are independent, with
$W_n(t)-W_n(r)\sim\mathcal N(0,t-r)$ for consecutive nodes $r<t$.
With unit cost per uniform or Gaussian draw, sampling and evaluating
\eqref{eq:T} require $O(N^d)$ operations apart from sorting.

The cubic products have frequencies $|j|_\infty\le3N$, so
$|j-k|_\infty\le4N$ for $|k|_\infty\le N$. Thus $4N+1$ grid points
in each direction suffice to avoid aliasing in the retained modes.

We store $u_N^n$ in Fourier space. Three inverse FFTs give the values of
$S(W_n(\eta_n))u_N^n$, $u_N^n$, and $T_n\overline{u_N^n}$ on the padded
grid. We then compute the two cubic products $F(S(W_n(\eta_n))u_N^n)$
and $(u_N^n)^2T_n\overline{u_N^n}$ pointwise. Two forward FFTs give
their Fourier coefficients for $|k|_\infty\le N$. The remaining
operations in \eqref{eq:step} are performed mode by mode.
The total cost per step, including sampling and sorting, is therefore
$O(N^d\log(2+N))$ operations.
\end{proof}

\section{Fourth-moment estimates for the linear flow}\label{sec:tools}

We use the following fourth-moment estimates for the linear flow in
Lemma~\ref{lem:gradient} and in the analysis of the first time step
in Lemma~\ref{lem:R4}.

\begin{lemma}\label{lem:one}
Let $d=1$ and $1/4<\beta<1/2$. For all $f\in L^2(\T)$, $t>0$ and
$a\in\R$,
\[
 \E\|S(a+B_t)f\|_{L^4}^4\le C_\beta(1+t^{-\beta})\|f\|_{L^2}^4.
\]
\end{lemma}

\begin{proof}
We first prove the estimate for trigonometric polynomials.
By orthogonality, we have
\begin{equation}\label{eq:fourth-expansion}
 \|S(a+B_t)f\|_{L^4}^4
 =\sum_{k_1+k_2=k_3+k_4}
 e^{-\iu(a+B_t)(k_1^2+k_2^2-k_3^2-k_4^2)}
 \wh f(k_1)\wh f(k_2)\overline{\wh f(k_3)\wh f(k_4)} .
\end{equation}
Since $k_1+k_2=k_3+k_4$, we have
\[
 k_1^2+k_2^2-k_3^2-k_4^2=2(k_1-k_3)(k_1-k_4).
\]
We therefore split the sum in \eqref{eq:fourth-expansion} into resonant
and nonresonant terms. For the resonant
terms, i.e., $k_1=k_3$ or $k_1=k_4$, the phase vanishes and their
contribution is
\[
 2\sum_{k_1,k_2\in\Z}|\wh f(k_1)|^2|\wh f(k_2)|^2
 -\sum_{k\in\Z}|\wh f(k)|^4\le 2\|f\|_{L^2}^4 .
\]
Taking expectations in \eqref{eq:fourth-expansion}, using
\eqref{eq:gaussian} for the nonresonant terms and then applying the
Cauchy--Schwarz inequality, we obtain
\begin{align}
 \E\|S(a+B_t)f\|_{L^4}^4
 &\le 2\|f\|_{L^2}^4+
 \sum_{\substack{k_1+k_2=k_3+k_4\\ k_1\ne k_3,\,k_1\ne k_4}}
 e^{-2t(k_1-k_3)^2(k_1-k_4)^2}\prod_{j=1}^4|\wh f(k_j)|\notag\\
 &\le 2\|f\|_{L^2}^4+
 \biggl(\,\sum_{\substack{k_1+k_2=k_3+k_4\\ k_1\ne k_3,\,k_1\ne k_4}}
 \prod_{j=1}^3|\wh f(k_j)|^2\,\biggr)^{1/2}\notag\\[-1pt]
 &\qquad{}\times
 \biggl(\,\sum_{\substack{k_1+k_2=k_3+k_4\\ k_1\ne k_3,\,k_1\ne k_4}}
 e^{-4t(k_1-k_3)^2(k_1-k_4)^2}|\wh f(k_4)|^2\,\biggr)^{1/2}.\label{eq:fourth-cs}
\end{align}
In the first factor on the right-hand side, $k_4$ is uniquely determined
by $k_1,k_2$ and $k_3$. Hence
\[
 \biggl(\,\sum_{\substack{k_1+k_2=k_3+k_4\\ k_1\ne k_3,\,k_1\ne k_4}}
 \prod_{j=1}^3|\wh f(k_j)|^2\,\biggr)^{1/2}
 \le\biggl(\,\sum_{k_1,k_2,k_3\in\Z}
 \prod_{j=1}^3|\wh f(k_j)|^2\,\biggr)^{1/2}
 =\|f\|_{L^2}^3 .
\]

We next estimate the square of the second factor in \eqref{eq:fourth-cs}.
For each fixed $k_4$, we set $p=k_1-k_4$ and $\ell=k_1-k_3$. Then
\begin{align*}
 &\sum_{\substack{k_1+k_2=k_3+k_4\\ k_1\ne k_3,\,k_1\ne k_4}}
 e^{-4t(k_1-k_3)^2(k_1-k_4)^2}|\wh f(k_4)|^2
 \\
 &\qquad=\sum_{k_4\in\Z}|\wh f(k_4)|^2
 \sum_{p\ne0}\sum_{\ell\ne0}e^{-4tp^2\ell^2}\\
 &\qquad=\|f\|_{L^2}^2\sum_{p\ne0}\sum_{\ell\ne0}e^{-4tp^2\ell^2}.
\end{align*}
To estimate the double sum, we use $e^{-4x}\le C_\beta x^{-2\beta}$
for $x>0$ to obtain
\begin{align*}
 \sum_{p\ne0}\sum_{\ell\ne0}e^{-4tp^2\ell^2}
 &\le C_\beta t^{-2\beta}\sum_{p\ne0}\sum_{\ell\ne0}
       |p|^{-4\beta}|\ell|^{-4\beta}\\
 &=C_\beta t^{-2\beta}
      \biggl(\sum_{p\ne0}|p|^{-4\beta}\biggr)^2\\
 &\le C_\beta t^{-2\beta},
\end{align*}
where the series converges since $4\beta>1$. Thus the second factor
is bounded by $C_\beta t^{-\beta}\|f\|_{L^2}$.

Substituting the estimates for the two factors into \eqref{eq:fourth-cs},
we obtain
\begin{align*}
 \E\|S(a+B_t)f\|_{L^4}^4
 &\le 2\|f\|_{L^2}^4+\|f\|_{L^2}^3
 C_\beta t^{-\beta}\|f\|_{L^2}\\
 &\le C_\beta(1+t^{-\beta})\|f\|_{L^2}^4 .
\end{align*}

We now extend the estimate to $L^2(\T)$ by density. For $f\in L^2(\T)$,
the isometry of $S$ and Parseval's identity give
\[
 \E\|S(a+B_t)(P_Nf-f)\|_{L^2}^2=\|P_Nf-f\|_{L^2}^2
 =\sum_{|k|>N}|\wh f(k)|^2\longrightarrow0 .
\]
Thus, along a subsequence,
\[
 S(a+B_t)P_{N_j}f\longrightarrow S(a+B_t)f
 \quad\text{a.e. on }\Omega\times\T .
\]
By Fatou's lemma,
\[
 \E\|S(a+B_t)f\|_{L^4}^4
 \le\liminf_{j\to\infty}\E\|S(a+B_t)P_{N_j}f\|_{L^4}^4
 \le C_\beta(1+t^{-\beta})\|f\|_{L^2}^4 .
\]
\nopagebreak[4]Thus the estimate holds for every $f\in L^2(\T)$.
\end{proof}

For $d\ge2$, we combine Lemma~\ref{lem:mixed} with an estimate of the
periodized Gaussian density.

\begin{lemma}\label{lem:high}
Let $d\ge2$ and $s>d/2$. There exist $0<\beta<1/2$ and $C>0$,
depending only on $d$ and $s$, such that for all $f\in H^{s-1}(\T^d)$,
$t>0$ and $a\in\R$,
\[
 \E\|S(a+B_t)f\|_{L^4}^4\le C(1+t^{-\beta})\|f\|_{H^{s-1}}^4.
\]
\end{lemma}

\begin{proof}
Set
\[
 \rho_t(m)=\sum_{\ell\in\Z}p_t(m+2\pi\ell).
\]
Using $S(m+2\pi\ell)=S(m)$ for $\ell\in\Z$ and Tonelli's theorem,
we obtain
\begin{align*}
 \E\|S(a+B_t)f\|_{L^4}^4
 &=\int_{\R}\|S(a+y)f\|_{L^4}^4p_t(y)\dd y\\
 &=\sum_{\ell\in\Z}\int_{2\pi\ell}^{2\pi(\ell+1)}
   \|S(m)f\|_{L^4}^4p_t(m-a)\dd m\\
 &=\int_0^{2\pi}\|S(m)f\|_{L^4}^4\rho_t(m-a)\dd m .
\end{align*}
Let $q>4$ be as in Lemma~\ref{lem:mixed}. By H\"older's inequality, we obtain
\begin{equation}\label{eq:period}
 \E\|S(a+B_t)f\|_{L^4}^4
 \le \|S(m)f\|_{L_m^qL_x^4}^4
 \|\rho_t(\cdot-a)\|_{L^{q/(q-4)}(0,2\pi)} .
\end{equation}
It remains to estimate the second factor on the right-hand side of
\eqref{eq:period} uniformly in $a$.

Since $\rho_t$ is $2\pi$-periodic, we have
\[
 \|\rho_t(\cdot-a)\|_{L^p(0,2\pi)}
 =\|\rho_t\|_{L^p(-\pi,\pi)},\qquad 1\le p\le\infty.
\]
To estimate $\|\rho_t\|_{L^\infty(-\pi,\pi)}$, we note that for $|m|\le\pi$,
\begin{equation}\label{eq:shift-bound}
 |m+2\pi\ell|\ge\pi|\ell|,\qquad \ell\in\Z.
\end{equation}
Combining \eqref{eq:gaussian} and \eqref{eq:shift-bound}, we then obtain
\begin{align*}
 \rho_t(m)
 &=\frac{1}{\sqrt{2\pi t}}\sum_{\ell\in\Z}
   \exp\!\left(-\frac{|m+2\pi\ell|^2}{2t}\right)\\
 &\le\frac{1}{\sqrt{2\pi t}}
   \left(1+2\sum_{\ell=1}^\infty e^{-\pi^2\ell^2/(2t)}\right)\\
 &\le\frac{1}{\sqrt{2\pi t}}
   \left(1+2\int_0^\infty e^{-\pi^2 y^2/(2t)}\dd y\right)\\
 &=\frac{1}{\sqrt{2\pi t}}+\frac{1}{\pi}.
\end{align*}
Moreover,
\begin{align*}
 \int_{-\pi}^{\pi}\rho_t(m)\dd m
 &=\sum_{\ell\in\Z}\int_{2\pi\ell-\pi}^{2\pi\ell+\pi}p_t(y)\dd y
 =\int_\R p_t(y)\dd y=1 .
\end{align*}
Interpolating between the above $L^1$ and $L^\infty$ bounds, we obtain
\begin{align*}
 \|\rho_t\|_{L^{q/(q-4)}(-\pi,\pi)}
 &\le \|\rho_t\|_{L^1(-\pi,\pi)}^{1-4/q}
 \|\rho_t\|_{L^\infty(-\pi,\pi)}^{4/q}\\
 &\lesssim (1+t^{-1/2})^{4/q}\lesssim 1+t^{-2/q}.
\end{align*}
Substituting this estimate into \eqref{eq:period} and applying
Lemma~\ref{lem:mixed}, we obtain
\begin{align*}
 \E\|S(a+B_t)f\|_{L^4}^4
 &\lesssim (1+t^{-2/q})\|S(m)f\|_{L_m^qL_x^4}^4\\
 &\lesssim (1+t^{-2/q})\|f\|_{H^{s-1}}^4 .
\end{align*}
\nopagebreak[4]Taking $\beta=2/q<1/2$ yields the desired bound.
\end{proof}

\section{A priori estimates for the exact and numerical solutions}\label{sec:bounds}
In this section, we give a local well-posedness result for \eqref{eq:nls}
and derive uniform $H^s$ bounds for the exact and numerical solutions.
We then use the estimates in Section~\ref{sec:tools} to bound the fourth
moment of $\|S(a)\nabla P_Nu(t)\|_{L^4}$.

As noted in the introduction, pathwise well-posedness of \eqref{eq:nls}
has been established globally in one dimension~\cite{CG} and locally
in higher dimensions~\cite{Robert,Tanaka}. In the latter case, the local
existence time in~\cite{Tanaka} and the Strichartz constants
in~\cite{Robert} depend on the Brownian path. Our error analysis, however, requires
uniform bounds on the moments of $\|u(t)\|_{H^s}$ for $0\le t\le T$.
We therefore give a direct proof of local well-posedness on a deterministic
time interval with an $H^s$ bound independent of the Brownian path.

\begin{proposition}\label{prop:bounds}
Let $d$ and $s$ be as in Theorem~\ref{thm:main} and let
$u_0\in H^s(\T^d)$ be deterministic. Suppose that \eqref{eq:time} holds
with $c_{d,s}$ sufficiently small. Then \eqref{eq:nls} is locally well-posed in
$H^s(\T^d)$ on the deterministic time interval $[0,T]$. The solution $u$
is adapted with paths in $C([0,T];H^s)$ and satisfies
\begin{equation}\label{eq:uniform}
 \sup_{0\le t\le T}\|u(t)\|_{H^s}
 \le 2\|u_0\|_{H^s}\quad\text{almost surely}.
\end{equation}
\end{proposition}

\begin{proof}
Fix a continuous Brownian path with $B_0=0$ and let $X=C([0,T];H^s)$.
We define the mapping $\mathcal T\colon X\to X$ by
\begin{equation}\label{eq:picard-iteration}
 (\mathcal T v)(t)=u_0+\iu\lambda\int_0^t
 S(-B_r)F(S(B_r)v(r))\dd r .
\end{equation}
We take as our working space
\[
 B=\{v\in X:\|v\|_X\le 2\|u_0\|_{H^s}\}.
\]
For any $v\in B$, it follows from \eqref{eq:picard-iteration} and
Lemma~\ref{lem:basic}\textup{(i)} that
\begin{equation}\label{eq:picard-uniform}
 \begin{aligned}
 \|\mathcal T v\|_X
 &\le \|u_0\|_{H^s}+C|\lambda|T\|v\|_X^3\\
 &\le \|u_0\|_{H^s}+8C|\lambda|T\|u_0\|_{H^s}^3\\
 &\le \frac32\|u_0\|_{H^s}.
 \end{aligned}
\end{equation}
Here $C$ depends only on $d$ and $s$. By \eqref{eq:time}, for $c_{d,s}$
sufficiently small, we have
\[
 8C|\lambda|T\|u_0\|_{H^s}^2<\frac12.
\]
Thus $\mathcal T$ maps $B$ into itself.

On the other hand, for any $v_1,v_2\in B$, another application of
Lemma~\ref{lem:basic}\textup{(i)} yields
\begin{equation}\label{eq:picard-contraction}
 \begin{aligned}
 \|\mathcal T v_1-\mathcal T v_2\|_X
 &\le C|\lambda|T\big(\|v_1\|_X^2+\|v_2\|_X^2\big)\|v_1-v_2\|_X\\
 &\le 8C|\lambda|T\|u_0\|_{H^s}^2\|v_1-v_2\|_X\\
 &\le \frac12\|v_1-v_2\|_X.
 \end{aligned}
\end{equation}
Thus $\mathcal T\colon B\to B$ is a contraction. 
By the contraction mapping principle, $\mathcal T$ has a unique fixed
point $v$ in $B$. A standard continuity argument based on
\eqref{eq:picard-iteration} and Lemma~\ref{lem:basic}\textup{(i)}
shows that every fixed point of $\mathcal T$ in $X$ belongs to $B$. This, together with
\eqref{eq:picard-iteration}--\eqref{eq:picard-contraction}, gives the
local well-posedness of \eqref{eq:nls}.

Furthermore, since $u(t)=S(B_t)v(t)$ and $v\in B$, we obtain
\[
 \sup_{0\le t\le T}\|u(t)\|_{H^s}
 =\|v\|_X\le 2\|u_0\|_{H^s},
\]
which proves \eqref{eq:uniform}.

Finally, to verify adaptedness, consider the Picard iterates
\[
 v^{(0)}(t)=u_0,\qquad v^{(m+1)}=\mathcal T v^{(m)},\qquad m\ge0.
\]
Since $u_0$ is deterministic, $v^{(0)}$ is adapted.
If $v^{(m)}$ is adapted, then
$S(-B_r)F(S(B_r)v^{(m)}(r))$ is $\F_r$-measurable.
As $\F_r\subseteq\F_t$ for $r\le t$, the Riemann sums for the integral
in \eqref{eq:picard-iteration} and their limit are $\F_t$-measurable. 
Thus each $v^{(m)}$ is adapted. Since $v^{(m)}\to v$ in $X$,
the limit $v$ is adapted, and so is $u$.
This completes the proof.
\end{proof}

\begin{lemma}[Boundedness of the numerical solution]\label{lem:num}
Under the assumptions of \mbox{Theorem~\ref{thm:main}}, the numerical solution
defined by \eqref{eq:step} satisfies
\begin{equation}\label{eq:num}
 \max_{0\le n\le M}\|u_N^n\|_{H^s}\le2\|u_0\|_{H^s}.
\end{equation}
\end{lemma}

\begin{proof}
It follows from \eqref{eq:step} that
\[
 \|u_N^{j+1}\|_{H^s}
 \le\|u_N^j\|_{H^s}
 +|\lambda|h\left(\|F(S(W_j(\eta_j))u_N^j)\|_{H^s}
 +\|(u_N^j)^2T_j\overline{u_N^j}\|_{H^s}\right).
\]
By the definition of $T_j$ in \eqref{eq:T}, we have
\begin{equation}\label{eq:mult}
 \|T_j f\|_{H^\sigma}\le2\|f\|_{H^\sigma},\qquad
 f\in P_NL^2,\quad\sigma\ge0 .
\end{equation}
Using \eqref{eq:mult} and Lemma~\ref{lem:basic}\textup{(i)}, we obtain
\[
 \|u_N^{j+1}\|_{H^s}
 \le\|u_N^j\|_{H^s}+C|\lambda|h\|u_N^j\|_{H^s}^3,
 \qquad 0\le j<M,
\]
where $C$ depends only on $d$ and $s$.

Since $u_N^0=P_Nu_0$, we have
$\|u_N^0\|_{H^s}\leq\|u_0\|_{H^s}$.
Assume that $\|u_N^j\|_{H^s}\leq2\|u_0\|_{H^s}$
for $0\leq j\leq n<M$. Summing the above inequality over
$0\leq j\leq n$ and using $(n+1)h\leq T$, we obtain
\begin{align*}
 \|u_N^{n+1}\|_{H^s}
 &\leq\|u_N^0\|_{H^s}
 +C|\lambda|h\sum_{j=0}^n\|u_N^j\|_{H^s}^3\\
 &\leq\|u_0\|_{H^s}
 +8C|\lambda|T\|u_0\|_{H^s}^3\\
 &\leq2\|u_0\|_{H^s},
\end{align*}
where we have used \eqref{eq:time} with $8Cc_{d,s}\leq1$.
This completes the induction.
\end{proof}

To estimate $R_4^n$, we need a fourth-moment bound for
$S(a)\nabla u_N(t)$, where $u_N(t)=P_Nu(t)$.

\begin{lemma}\label{lem:gradient}
Under the assumptions of Theorem~\ref{thm:main}, let
$1/4<\beta<1/2$ if $d=1$ and let $\beta$ be as in Lemma~\ref{lem:high}
if $d\ge2$. Then, for every deterministic $a\in\R$ and $0<t\le T$,
\[
 \E\|S(a)\nabla u_N(t)\|_{L^4}^4\le C_\beta(1+t^{-\beta}),
\]
where $C_\beta$ is independent of $a,t$ and $N$.
\end{lemma}

\begin{proof}
Applying $S(a)\nabla P_N$ to \eqref{eq:mild} yields
\begin{equation}\label{eq:gradient-duhamel}
 S(a)\nabla u_N(t)=S(a+B_t)\nabla P_Nu_0
 +\iu\lambda\int_0^t S(a+B_t-B_r)\nabla P_NF(u(r))\dd r .
\end{equation}
For the first term on the right-hand side, we apply Lemma~\ref{lem:one}
or~\ref{lem:high} componentwise to obtain
\begin{equation}\label{eq:gradient-linear}
 \E\|S(a+B_t)\nabla P_Nu_0\|_{L^4}^4
 \le C_\beta(1+t^{-\beta})\|\nabla P_Nu_0\|_{H^{s-1}}^4
 \le C_\beta(1+t^{-\beta})\|u_0\|_{H^s}^4 .
\end{equation}
For the second term on the right-hand side, by H\"older's inequality
in time and Tonelli's~theorem, we~obtain
\begin{equation}\label{eq:gradient-holder}
 \E\left\|\int_0^t S(a+B_t-B_r)\nabla P_NF(u(r))\dd r\right\|_{L^4}^4
 \le t^3\int_0^t\E\|S(a+B_t-B_r)\nabla P_NF(u(r))\|_{L^4}^4\dd r .
\end{equation}
For $0\le r<t$, it follows from Proposition~\ref{prop:bounds} that
$\nabla P_NF(u(r))$ is $\F_r$-measurable. Since
$B_t-B_r\sim\mathcal N(0,t-r)$ is independent of $\F_r$, we obtain
\begin{align}
 &\E\big[\|S(a+B_t-B_r)\nabla P_NF(u(r))\|_{L^4}^4\mid\F_r\big]\notag\\
 &\qquad=\int_\R p_{t-r}(y)\|S(a+y)\nabla P_NF(u(r))\|_{L^4}^4\dd y\notag\\
 &\qquad\le C_\beta\big(1+(t-r)^{-\beta}\big)\|\nabla P_NF(u(r))\|_{H^{s-1}}^4,\label{eq:gradient-conditional}
\end{align}
where the last inequality follows from Lemma~\ref{lem:one} or~\ref{lem:high}.
By \eqref{eq:uniform} and Lemma~\ref{lem:basic}\textup{(i)},
\[
 \|\nabla P_NF(u(r))\|_{H^{s-1}}^4
 \le\|F(u(r))\|_{H^s}^4
 \lesssim\|u(r)\|_{H^s}^{12}
 \lesssim\|u_0\|_{H^s}^{12}.
\]
Substituting this estimate into \eqref{eq:gradient-conditional} and applying
Lemma~\ref{lem:conditional}\textup{(i)}, we obtain
\[
 \E\|S(a+B_t-B_r)\nabla P_NF(u(r))\|_{L^4}^4
 \le C_\beta\big(1+(t-r)^{-\beta}\big)\|u_0\|_{H^s}^{12}.
\]
Returning to \eqref{eq:gradient-holder} and using $\beta<1$, we obtain
\begin{align}
 &\E\left\|\int_0^t S(a+B_t-B_r)\nabla P_NF(u(r))\dd r\right\|_{L^4}^4\notag\\
 &\qquad\le C_\beta t^3\|u_0\|_{H^s}^{12}\int_0^t\big(1+(t-r)^{-\beta}\big)\dd r\notag\\
 &\qquad=C_\beta t^3\|u_0\|_{H^s}^{12}\left(t+\frac{t^{1-\beta}}{1-\beta}\right)
 \le C_{\beta,T}\|u_0\|_{H^s}^{12}.\label{eq:gradient-integral}
\end{align}
Finally, combining \eqref{eq:gradient-duhamel}, \eqref{eq:gradient-linear}
and \eqref{eq:gradient-integral} gives
\[
 \E\|S(a)\nabla u_N(t)\|_{L^4}^4
 \le C_\beta(1+t^{-\beta})\|u_0\|_{H^s}^4
 +C_{\beta,T}|\lambda|^4\|u_0\|_{H^s}^{12}
 \le C_\beta(1+t^{-\beta}).
\]
\nopagebreak[4]The constant $C_\beta$ is independent of $a$, $t$ and $N$.
\end{proof}

\section{Proof of Theorem~\texorpdfstring{\ref{thm:main}}{1.1}}\label{sec:global}

In this section, we derive an error recursion and estimate the local
errors and the stability term separately. We then use Doob's maximal
inequality to control the accumulated quadrature errors. Finally, we
apply the discrete Gronwall inequality to obtain \eqref{eq:main}.

Since the transformation $v(t)=S(-B_t)u(t)$ removes the linear stochastic
term and preserves the $L^2$ error, we set
\[
 e_n=v(t_n)-v_N^n=S(-B_{t_n})\big(u(t_n)-u_N^n\big).
\]
For $w\in P_NL^2$, set
\begin{equation}\label{eq:phi}
 \Psi^n(w)
 =\iu\lambda h S(-B_{t_n+\eta_n})P_N F(S(W_n(\eta_n))w)
 +\iu\lambda h S(-B_{t_n})P_N(w^2T_n\overline w).
\end{equation}
With this notation, \eqref{eq:vnum} reads
\[
 v_N^{n+1}=v_N^n+\Psi^n(u_N^n).
\]
Subtracting \eqref{eq:vnum} from \eqref{eq:freeze} and then adding and
subtracting $\Psi^n(u_N(t_n))$, we obtain
\[
 e_{n+1}
 =e_n+R_1^n+R_2^n+S(-B_{t_n})I_1(t_n)-\Psi^n(u_N(t_n))
 +\Psi^n(u_N(t_n))-\Psi^n(u_N^n).
\]
By \eqref{eq:res3} and \eqref{eq:R4},
\[
 S(-B_{t_n})I_1(t_n)-\Psi^n(u_N(t_n))=R_3^n+R_4^n .
\]
Hence
\begin{equation}\label{eq:recurrence}
 e_{n+1}=e_n+R_1^n+R_2^n+R_3^n+R_4^n
            +\Psi^n(u_N(t_n))-\Psi^n(u_N^n).
\end{equation}

\subsection{Local error estimates}\label{sec:local}

\begin{lemma}\label{lem:R12}
Under the assumptions of Theorem~\ref{thm:main}, the local errors
$R_1^n$ and $R_2^n$ defined in \eqref{eq:R1} and \eqref{eq:R2} satisfy
\[
 \|R_1^n\|_{L^2}\le Ch^2,\qquad \|R_2^n\|_{L^2}\le ChN^{-s},
 \qquad 0\le n<M .
\]
\end{lemma}

\begin{proof}
Using the definition of $R_1^n$ in \eqref{eq:R1} together with
\eqref{eq:uniform} and Lemma~\ref{lem:basic}\textup{(ii)}, we obtain
\begin{align*}
 \|R_1^n\|_{L^2}
 &\le C\int_0^h\|u(t_n+r)-S(W_n(r))u(t_n)\|_{L^2}\dd r\\
 &\le C\int_0^h\|v(t_n+r)-v(t_n)\|_{L^2}\dd r .
\end{align*}
By \eqref{eq:v}, Lemma~\ref{lem:basic}\textup{(i)} and \eqref{eq:uniform}, we have
\[
 \|v(t_n+r)-v(t_n)\|_{L^2}
 \le|\lambda|\int_{t_n}^{t_n+r}\|F(u(t))\|_{L^2}\dd t
 \le C\int_{t_n}^{t_n+r}\|u(t)\|_{H^s}^3\dd t
 \le Cr .
\]
Consequently,
\[
 \|R_1^n\|_{L^2}\le C\int_0^h r\dd r\le Ch^2 .
\]
By the definition of $R_2^n$ in \eqref{eq:R2}, we have
\begin{align*}
 \|R_2^n\|_{L^2}
 &\le C\int_0^h\|(I-P_N)F(S(W_n(r))u(t_n))\|_{L^2}\dd r\\
 &\quad+C\int_0^h\|F(S(W_n(r))u(t_n))-F(S(W_n(r))u_N(t_n))\|_{L^2}\dd r .
\end{align*}
Using $\|(I-P_N)f\|_{L^2}\le N^{-s}\|f\|_{H^s}$ together with
Lemma~\ref{lem:basic} and \eqref{eq:uniform}, we obtain
\begin{align*}
 \|R_2^n\|_{L^2}
 &\le ChN^{-s}\|u(t_n)\|_{H^s}^3
 +Ch\|u(t_n)\|_{H^s}^2\|(I-P_N)u(t_n)\|_{L^2}\\
 &\le ChN^{-s}\|u(t_n)\|_{H^s}^3\le ChN^{-s}.
\end{align*}
\nopagebreak[4]This proves both estimates.
\end{proof}

We next establish second-moment estimates for the quadrature errors
$R_3^n$ and $R_4^n$. In the next two proofs, for each fixed $n$, we write
\[
 \E_\eta[\,\cdot\,]:=\E[\,\cdot\mid\F_{t_{n+1}}].
\]

\begin{lemma}\label{lem:R3}
Under the assumptions of Theorem~\ref{thm:main}, the quadrature error
$R_3^n$ in \eqref{eq:res3} satisfies
\[
 \sum_{n=0}^{M-1}\E\|R_3^n\|_{L^2}^2\lesssim (h+N^{-s})^2 .
\]
\end{lemma}

\begin{proof}
Substituting \eqref{eq:I11} into the definition of $R_3^n$ in
\eqref{eq:res3}, we obtain
\[
 \wh{R_3^n}(k)=\iu\lambda e^{\iu B_{t_n}|k|^2}
 \frqsum\fourprod D_n(k_1),
\]
where
\begin{equation}\label{eq:D}
 D_n(k_1)=\mainint-\frac{h}{m_{k_1}}\sum_{\ell=1}^{m_{k_1}}\onedraw{\ell}.
\end{equation}
In particular, $D_n(0)=0$.

By Parseval's identity and Minkowski's inequality in $\ell_k^2$, we obtain
\begin{align*}
 \|R_3^n\|_{L^2}
 &=|\lambda|\Biggl(\,\sum_{|k|_\infty\le N}
 \biggl|\,\sum_{\substack{k_1+k_2+k_3=k\\ |k_j|_\infty\le N}}
       \fourprod D_n(k_1)\,\biggr|^2\,\Biggr)^{1/2}\\
 &\le |\lambda|\sum_{|k_2|_\infty,\,|k_3|_\infty\le N}
 |\wh u(t_n,k_2)\wh u(t_n,k_3)|
 \biggl(\,\sum_{\substack{|k_1|_\infty\le N\\|k_1+k_2+k_3|_\infty\le N}}
       |\wh{\bar u}(t_n,k_1)D_n(k_1)|^2\,\biggr)^{1/2}.
\end{align*}
Here we used $k_1=k-k_2-k_3$ for fixed $k_2,k_3$. Since $s>d/2$,
the Cauchy--Schwarz inequality gives
\[
 \sum_{k\in\Z^d}|\wh u(t_n,k)|
 \le\biggl(\sum_{k\in\Z^d}\la{k}^{-2s}\biggr)^{1/2}\|u(t_n)\|_{H^s}
 \lesssim\|u(t_n)\|_{H^s}.
\]
Dropping the restriction $|k_1+k_2+k_3|_\infty\le N$ and using the above
estimate, we obtain
\begin{align}
 \|R_3^n\|_{L^2}
 &\le |\lambda|\biggl(\sum_{|k|_\infty\le N}|\wh u(t_n,k)|\biggr)^2
 \biggl(\sum_{|k_1|_\infty\le N}
       |\wh{\bar u}(t_n,k_1)D_n(k_1)|^2\biggr)^{1/2}\notag\\
 &\lesssim \|u(t_n)\|_{H^s}^2
 \biggl(\sum_{|k_1|_\infty\le N}
       |\wh{\bar u}(t_n,k_1)D_n(k_1)|^2\biggr)^{1/2}.\label{eq:R3path}
\end{align}
By Proposition~\ref{prop:bounds}, $u(t_n)$ is $\F_{t_n}$-measurable.
Squaring \eqref{eq:R3path} and taking conditional expectation with respect
to $\F_{t_n}$, we obtain
\begin{equation}\label{eq:R3cond}
 \E[\|R_3^n\|_{L^2}^2\mid\F_{t_n}]
 \lesssim\|u(t_n)\|_{H^s}^4
 \sum_{|k_1|_\infty\le N}|\wh{\bar u}(t_n,k_1)|^2
                   \E[|D_n(k_1)|^2\mid\F_{t_n}] .
\end{equation}
The Fourier coefficients in \eqref{eq:R3cond} satisfy
\[
 \sum_{|k_1|_\infty\le N}\la{k_1}^{2s}|\wh{\bar u}(t_n,k_1)|^2
 \le\|u(t_n)\|_{H^s}^2.
\]
In view of \eqref{eq:uniform} and $Mh=T$, it therefore suffices to prove
\begin{equation}\label{eq:Dtarget}
 \E[|D_n(k_1)|^2\mid\F_{t_n}]
 \lesssim h(h+N^{-s})^2\la{k_1}^{2s},\qquad |k_1|_\infty\le N .
\end{equation}

To prove \eqref{eq:Dtarget}, we first take the conditional expectation
with respect to $\F_{t_{n+1}}$. The process $W_n$ is
$\F_{t_{n+1}}$-measurable, and the sampling times are independent
of $\F_{t_{n+1}}$. 
Fix $k_1$ with $0<|k_1|_\infty\le N$. We prove \eqref{eq:Dtarget}
separately for $s<2$ and $s\ge2$.

Suppose first that $s<2$. By \eqref{eq:D}, we have
\[
 D_n(k_1)=\frac{1}{m_{k_1}}\sum_{\ell=1}^{m_{k_1}}
 \left(\mainint-h\onedraw{\ell}\right).
\]
Given $\F_{t_{n+1}}$, the summands in $D_n(k_1)$ are independent
and, by \eqref{eq:unbiased}, have mean zero. Hence the cross terms
vanish, and we obtain
\begin{align*}
 \E_\eta|D_n(k_1)|^2
 &=\frac{1}{m_{k_1}^2}\sum_{\ell=1}^{m_{k_1}}\E_\eta
   \left|\mainint-h\onedraw{\ell}\right|^2\\
 &=\frac{1}{m_{k_1}}\E_\eta
   \left|\mainint-h\onedraw{1}\right|^2 .
\end{align*}
By Lemma~\ref{lem:quad} and $|\mainphase{r}|=1$, we obtain
\[
 \E_\eta|D_n(k_1)|^2
 \le \frac{h}{m_{k_1}}\int_0^h|\mainphase{r}|^2\dd r
 =\frac{h^2}{m_{k_1}} .
\]
By Lemma~\ref{lem:conditional}\textup{(ii)} and \eqref{eq:mk},
\begin{equation}\label{eq:D-low}
 \E[|D_n(k_1)|^2\mid\F_{t_n}]
 =\E\big[\E_\eta|D_n(k_1)|^2\mid\F_{t_n}\big]
 \le \frac{h^2}{m_{k_1}}\le h(h+N^{-s})^2\la{k_1}^{2s}.
\end{equation}

Suppose now that $s\ge2$. Then $m_{k_1}=1$. By \eqref{eq:D},
Lemma~\ref{lem:quad} and $|e^{\iu x}-1|\le |x|$, we obtain
\begin{align*}
 \E_\eta |D_n(k_1)|^2
 &=\E_\eta\left|\int_0^h\big(\mainphase{r}-1\big)\dd r
      -h\big(\onedraw{1}-1\big)\right|^2\\
 &\le h\int_0^h|\mainphase{r}-1|^2\dd r\\
 &\le4h|k_1|^4\int_0^h|W_n(r)|^2\dd r .
\end{align*}
We now take conditional expectations with respect to $\F_{t_n}$.
By Lemma~\ref{lem:conditional}\textup{(ii)}, Tonelli's theorem and
\eqref{eq:increment}, we obtain
\begin{align}
 \E[|D_n(k_1)|^2\mid\F_{t_n}]
 &=\E\big[\E_\eta|D_n(k_1)|^2\mid\F_{t_n}\big]\notag\\
 &\le4h|k_1|^4\int_0^h \E[|W_n(r)|^2\mid\F_{t_n}]\dd r\notag\\
 &=4h|k_1|^4\int_0^h r\dd r=2h^3|k_1|^4\notag\\
 &\le 2h(h+N^{-s})^2\la{k_1}^{2s}.\label{eq:D-high}
\end{align}

Since $D_n(0)=0$, estimates \eqref{eq:D-low} and \eqref{eq:D-high}
prove \eqref{eq:Dtarget} for all $|k_1|_\infty\le N$. Combining
\eqref{eq:R3cond} and \eqref{eq:Dtarget} with \eqref{eq:uniform}, we obtain
\[
 \E[\|R_3^n\|_{L^2}^2\mid\F_{t_n}]
 \lesssim h(h+N^{-s})^2\|u(t_n)\|_{H^s}^6
 \lesssim h(h+N^{-s})^2 .
\]
Applying Lemma~\ref{lem:conditional}\textup{(i)} and summing over $n$, we obtain
\[
 \sum_{n=0}^{M-1}\E\|R_3^n\|_{L^2}^2
 =\sum_{n=0}^{M-1}\E\big[\E[\|R_3^n\|_{L^2}^2\mid\F_{t_n}]\big]
 \lesssim Mh(h+N^{-s})^2=T(h+N^{-s})^2 .
\]
\nopagebreak[4]This gives the required bound for $R_3^n$.
\end{proof}

Next, we estimate $R_4^n$ in physical space, using the fact that all
Fourier modes in the remainder share the same sampling time $\eta_n$.

\begin{lemma}\label{lem:R4}
Under the assumptions of Theorem~\ref{thm:main}, the quadrature error
$R_4^n$ in \eqref{eq:R4} satisfies
\[
 \sum_{n=0}^{M-1}\E\|R_4^n\|_{L^2}^2\lesssim h^2 .
\]
\end{lemma}

\begin{proof}
Substituting \eqref{eq:I12} into the definition of $R_4^n$ in
\eqref{eq:R4} and taking the inverse Fourier~transform, we~obtain
\begin{align*}
 R_4^n
 &=\iu\lambda S(-B_{t_n})P_N\int_0^h
 \big[S(-W_n(r))F(S(W_n(r))w)-w^2S(-2W_n(r))\overline w\big]\dd r\\
 &\quad-\iu\lambda h S(-B_{t_n})P_N
 \big[S(-W_n(\eta_n))F(S(W_n(\eta_n))w)-w^2S(-2W_n(\eta_n))\overline w\big],
\end{align*}
where $w=u_N(t_n)$.

Since $w$ and $W_n$ are $\F_{t_{n+1}}$-measurable
and $\eta_n\sim\nobreak\mathcal U([0,h])$ is independent of $\F_{t_{n+1}}$,
Lemma~\ref{lem:quad}~gives
\[
 \E_\eta\|R_4^n\|_{L^2}^2
 \le |\lambda|^2h\int_0^h
 \bigl\|S(-W_n(r))F(S(W_n(r))w)-w^2S(-2W_n(r))\overline w\bigr\|_{L^2}^2\dd r .
\]
By Lemma~\ref{lem:conditional}\textup{(i)} and Tonelli's theorem, we obtain
\begin{align}
 \E\|R_4^n\|_{L^2}^2
 &=\E\bigl[\E_\eta\|R_4^n\|_{L^2}^2\bigr]\notag\\
 &\le |\lambda|^2h\int_0^h
 \E\bigl\|S(-W_n(r))F(S(W_n(r))w)-w^2S(-2W_n(r))\overline w\bigr\|_{L^2}^2\dd r .\label{eq:R4average}
\end{align}

To estimate the difference in \eqref{eq:R4average}, let
\[
 f=S(\theta W_n(r))w,\qquad
 g=S((\theta-2)W_n(r))\overline w,\qquad 0\le\theta\le1 .
\]
By the fundamental theorem of calculus,
\[
 S(-W_n(r))F(S(W_n(r))w)-w^2S(-2W_n(r))\overline w
 =\int_0^1\partial_\theta\big[S(-\theta W_n(r))(f^2g)\big]\dd\theta .
\]
Since $w$ is a trigonometric polynomial, we have
\[
 \partial_\theta f=\iu W_n(r)\Delta f,\qquad
 \partial_\theta g=\iu W_n(r)\Delta g.
\]
Thus
\[
 \partial_\theta\big[S(-\theta W_n(r))(f^2g)\big]
 =-\iu W_n(r)S(-\theta W_n(r))
 \big[\Delta(f^2g)-2fg\Delta f-f^2\Delta g\big].
\]
By the product rule,
\[
 \Delta(f^2g)-2fg\Delta f-f^2\Delta g
 =g\big[\Delta(f^2)-2f\Delta f\big]+2\nabla(f^2)\cdot\nabla g
 =2g\nabla f\cdot\nabla f+4f\nabla f\cdot\nabla g.
\]
Consequently,
\begin{align*}
 &S(-W_n(r))F(S(W_n(r))w)-w^2S(-2W_n(r))\overline w\\
 &\qquad=-\iu W_n(r)\int_0^1 S(-\theta W_n(r))
 \big[2g\nabla f\cdot\nabla f+4f\nabla f\cdot\nabla g\big]\dd\theta .
\end{align*}
We now return to \eqref{eq:R4average}. By the Cauchy--Schwarz inequality
in $\theta$ and H\"older's inequality in~$x$, we~obtain
\begin{align*}
 &\big\|S(-W_n(r))F(S(W_n(r))w)-w^2S(-2W_n(r))\overline w\big\|_{L^2}^2\\
 &\quad\le |W_n(r)|^2\int_0^1
       \|2g\nabla f\cdot\nabla f+4f\nabla f\cdot\nabla g\|_{L^2}^2\dd\theta\\
 &\quad\lesssim |W_n(r)|^2\int_0^1\big(
      \|g\|_{L^\infty}^2\|\nabla f\|_{L^4}^4
      +\|f\|_{L^\infty}^2\|\nabla f\|_{L^4}^2\|\nabla g\|_{L^4}^2\big)\dd\theta\\
 &\quad\lesssim |W_n(r)|^2\|w\|_{H^s}^2\int_0^1
      \big(\|\nabla f\|_{L^4}^4+\|\nabla g\|_{L^4}^4\big)\dd\theta .
\end{align*}
Here we used $H^s\hookrightarrow L^\infty$ and
$\|f\|_{H^s}=\|g\|_{H^s}=\|w\|_{H^s}$.

Since $\nabla g=\overline{S((2-\theta)W_n(r))\nabla w}$,
\eqref{eq:R4average}, \eqref{eq:uniform} and Tonelli's theorem yield
\begin{align}
 \E\|R_4^n\|_{L^2}^2
 &\lesssim h\int_0^h\int_0^1
 \E\big[|W_n(r)|^2\|S(\theta W_n(r))\nabla w\|_{L^4}^4\big]\dd\theta\dd r\notag\\
 &\quad+h\int_0^h\int_0^1
 \E\big[|W_n(r)|^2\|S((2-\theta)W_n(r))\nabla w\|_{L^4}^4\big]\dd\theta\dd r .
 \label{eq:R4moments}
\end{align}
To bound the right-hand side of \eqref{eq:R4moments}, it suffices to estimate
\[
 \E\big[|W_n(r)|^2\|S(cW_n(r))\nabla w\|_{L^4}^4\big],
\]
where $c=\theta$ in the first integral and $c=2-\theta$ in the second.

Let $\beta$ be as in Lemma~\ref{lem:gradient}. For $n\ge1$ and $0<r\le h$,
$w$ is $\F_{t_n}$-measurable and $W_n(r)\sim\mathcal N(0,r)$ is
independent of $\F_{t_n}$. Hence
\begin{align*}
 \E\big[|W_n(r)|^2\|S(cW_n(r))\nabla w\|_{L^4}^4\big]
 &=\int_{\R}y^2p_r(y)\E\|S(cy)\nabla w\|_{L^4}^4\dd y\\
 &\lesssim (1+t_n^{-\beta})\int_{\R}y^2p_r(y)\dd y
 =r(1+t_n^{-\beta}),
\end{align*}
where the inequality follows from Lemma~\ref{lem:gradient} with $a=cy$
and the last equality follows from
$\int_\R y^2p_r(y)\dd y=\E|W_n(r)|^2=r$.
By \eqref{eq:R4moments},
\begin{equation}\label{eq:R4positive}
 \E\|R_4^n\|_{L^2}^2
 \lesssim h\int_0^h r(1+t_n^{-\beta})\dd r
 \lesssim h^3(1+t_n^{-\beta}),\qquad 1\le n<M .
\end{equation}

Since Lemma~\ref{lem:gradient} applies only for $t>0$, we treat $n=0$
separately. In this case $w=P_Nu_0$ and $W_0(r)=B_r$. For $0<r\le h$, we have
\begin{equation}\label{eq:R4density}
 \E\big[|B_r|^2\|S(cB_r)\nabla P_Nu_0\|_{L^4}^4\big]
 =\int_{\R}y^2p_r(y)\|S(cy)\nabla P_Nu_0\|_{L^4}^4\dd y .
\end{equation}
To estimate the integral in \eqref{eq:R4density}, we absorb the factor $y^2$
into a Gaussian density of larger variance. Indeed,
\[
 y^2p_r(y)=4\sqrt{2}\,r\,\frac{y^2}{4r}e^{-y^2/(4r)}p_{2r}(y)
 \lesssim r p_{2r}(y).
\]
For $c>0$, we have $cB_{2r}\sim\mathcal N(0,2c^2r)$. Substituting the
above density estimate into \eqref{eq:R4density} and then applying
Lemma~\ref{lem:one} or~\ref{lem:high}, we obtain
\begin{align*}
\E\big[|B_r|^2\|S(cB_r)\nabla P_Nu_0\|_{L^4}^4\big]
&\lesssim r\,\E\|S(cB_{2r})\nabla P_Nu_0\|_{L^4}^4\\
&\lesssim r\big[1+(c^2r)^{-\beta}\big]\|u_0\|_{H^s}^4 .
\end{align*}
Combining this estimate with \eqref{eq:R4moments}, we obtain
\[
 \E\|R_4^0\|_{L^2}^2
 \lesssim h\int_0^h\!\int_0^1
 \big[r+\big(\theta^{-2\beta}+(2-\theta)^{-2\beta}\big)r^{1-\beta}\big]
 \dd\theta\dd r .
\]
Since $2\beta<1$, we have
\[
 \int_0^1\theta^{-2\beta}\dd\theta=\frac{1}{1-2\beta},
 \qquad \int_0^1(2-\theta)^{-2\beta}\dd\theta\le1 .
\]
Consequently,
\begin{equation}\label{eq:R4initial}
 \E\|R_4^0\|_{L^2}^2
 \lesssim h\int_0^h(r+r^{1-\beta})\dd r
 =\frac{h^3}{2}+\frac{h^{3-\beta}}{2-\beta}\lesssim h^{3-\beta}.
\end{equation}

Summing \eqref{eq:R4positive} over $1\le n<M$ and using \eqref{eq:R4initial}
for the first step, we obtain
\[
 \sum_{n=0}^{M-1}\E\|R_4^n\|_{L^2}^2
 \lesssim h^{3-\beta}+h^2\left(T+h\sum_{n=1}^{M-1}t_n^{-\beta}\right).
\]
Since $0<\beta<1$, we have
\[
 h\sum_{n=1}^{M-1}t_n^{-\beta}
 \le\int_0^T t^{-\beta}\dd t
 =\frac{T^{1-\beta}}{1-\beta}.
\]
Using this bound and $h\le T$, we then obtain
\[
 \sum_{n=0}^{M-1}\E\|R_4^n\|_{L^2}^2
 \lesssim h^{3-\beta}+h^2\lesssim h^2 .
\]
\nopagebreak[4]This concludes the proof of the lemma.
\end{proof}

\subsection{Stability estimate}\label{sec:stab}

\begin{lemma}\label{lem:stab}
Under the assumptions of Theorem~\ref{thm:main}, the map $\Psi^n$
defined in \eqref{eq:phi} satisfies
\[
 \|\Psi^n(u_N(t_n))-\Psi^n(u_N^n)\|_{L^2}\le Ch\|e_n\|_{L^2},
 \qquad 0\le n<M .
\]
\end{lemma}

\begin{proof}
It follows from \eqref{eq:phi} that
\begin{align*}
 \|\Psi^n(u_N(t_n))-\Psi^n(u_N^n)\|_{L^2}
 &\le |\lambda|h
 \big\|F(S(W_n(\eta_n))u_N(t_n))-F(S(W_n(\eta_n))u_N^n)\big\|_{L^2}\\
 &\quad+|\lambda|h
 \big\|u_N(t_n)^2T_n\overline{u_N(t_n)}
 -(u_N^n)^2T_n\overline{u_N^n}\big\|_{L^2}.
\end{align*}
By Lemma~\ref{lem:basic}\textup{(ii)} together with \eqref{eq:uniform} and
\eqref{eq:num}, the first term on the right-hand side is~bounded~by
\begin{align*}
 &C|\lambda|h\big(\|u_N(t_n)\|_{H^s}^2+\|u_N^n\|_{H^s}^2\big)
 \|u_N(t_n)-u_N^n\|_{L^2}
 \le Ch\|u_N(t_n)-u_N^n\|_{L^2}.
\end{align*}
Similarly, by Lemma~\ref{lem:basic}\textup{(ii)} together with
\eqref{eq:uniform}, \eqref{eq:num} and \eqref{eq:mult}, the second term is bounded by
\begin{align*}
 &C|\lambda|h\|u_N(t_n)-u_N^n\|_{L^2}
 \|u_N(t_n)+u_N^n\|_{H^s}\|T_n\overline{u_N(t_n)}\|_{H^s}\\
 &\quad+C|\lambda|h\|u_N^n\|_{H^s}^2
 \big\|T_n(\overline{u_N(t_n)}-\overline{u_N^n})\big\|_{L^2}\\
 &\quad\le Ch\|u_N(t_n)-u_N^n\|_{L^2}.
\end{align*}
Combining the above estimates, we obtain
\begin{align*}
 \|\Psi^n(u_N(t_n))-\Psi^n(u_N^n)\|_{L^2}
 &\le Ch\|u_N(t_n)-u_N^n\|_{L^2}\\
 &=Ch\|P_N(u(t_n)-u_N^n)\|_{L^2}\\
 &\le Ch\|e_n\|_{L^2}.
\end{align*}
\nopagebreak[4]This proves the stability estimate.
\end{proof}

\subsection{Global error estimate}\label{sec:proof}

Recall from \eqref{eq:recurrence} that
\[
 e_{n+1}=e_n+R_1^n+R_2^n+R_3^n+R_4^n
          +\Psi^n(u_N(t_n))-\Psi^n(u_N^n).
\]
To estimate the accumulated quadrature errors, we set
\[
 \M_0=0,\qquad \M_m=\sum_{n=0}^{m-1}(R_3^n+R_4^n),\qquad 1\le m\le M .
\]
Summing the above recursion over $0\le n<m$ and applying Lemma~\ref{lem:stab},
we obtain
\[
 \|e_m\|_{L^2}\le\|e_0\|_{L^2}
 +\sum_{n=0}^{m-1}\big(\|R_1^n\|_{L^2}+\|R_2^n\|_{L^2}\big)
 +\|\M_m\|_{L^2}+Ch\sum_{n=0}^{m-1}\|e_n\|_{L^2} .
\]
Since $u_N^0=P_Nu_0$ and $B_0=0$, we have
\[
 \|e_0\|_{L^2}=\|(I-P_N)u_0\|_{L^2}\le N^{-s}\|u_0\|_{H^s}.
\]
Moreover, Lemma~\ref{lem:R12} yields
\[
 \sum_{n=0}^{m-1}\big(\|R_1^n\|_{L^2}+\|R_2^n\|_{L^2}\big)
 \le Cmh(h+N^{-s})\le CT(h+N^{-s}).
\]
Hence
\begin{equation}\label{eq:globalerr}
 \|e_m\|_{L^2}\le C(h+N^{-s})
   +\|\M_m\|_{L^2}
   +Ch\sum_{n=0}^{m-1}\|e_n\|_{L^2} .
\end{equation}

To apply Doob's maximal inequality, we first show that $(\M_m)_{m=0}^M$
is a martingale.\newline
For $0\le n\le M$, let
\[
 \G_n=\F_{t_n}\vee
 \sigma\big(\eta_j,\eta_{j,k,\ell}:
 0\le j<n,\ 0<|k|_\infty\le N,\ 1\le\ell\le m_k\big),
\]
where $\vee$ denotes the join of two $\sigma$-algebras.
Then $\G_0=\F_0$ and $\G_n\subseteq\G_{n+1}$ for $n<M$.

\Needspace*{5\baselineskip}
By Proposition~\ref{prop:bounds} and the definition of $W_n$, both
$u_N(t_n)$ and $W_n$ are $\F_{t_{n+1}}$-measurable. Since the sampling
times at step $n$ are $\G_{n+1}$-measurable, it follows from
\eqref{eq:res3} and \eqref{eq:R4} that $R_3^n$ and $R_4^n$ are also
$\G_{n+1}$-measurable. Hence $(\M_m)_{m=0}^M$ is adapted to
$(\G_m)_{m=0}^M$. Its square integrability follows from
Lemmas~\ref{lem:R3} and~\ref{lem:R4}.

The random times drawn at step $n$ are independent of
$\G_n\vee\F_{t_{n+1}}$ and uniformly distributed on $[0,h]$.
Thus, by \eqref{eq:unbiased}, both quadrature rules are conditionally
unbiased, and we have
\[
 \E[R_i^n\mid\G_n\vee\F_{t_{n+1}}]=0,\qquad i=3,4 .
\]
It follows from Lemma~\ref{lem:conditional}\textup{(ii)} that
\[
 \E[R_i^n\mid\G_n]
 =\E\big[\E[R_i^n\mid\G_n\vee\F_{t_{n+1}}]\mid\G_n\big]=0,\qquad i=3,4 .
\]
Consequently, for $0\le m<M$, we have
\begin{align*}
 \E[\M_{m+1}\mid\G_m]
 &=\M_m+\E[R_3^m+R_4^m\mid\G_m]=\M_m.
\end{align*}
Thus $(\M_m)_{m=0}^M$ is an $L^2(\T^d)$-valued martingale with respect to
$(\G_m)_{m=0}^M$.

By Lemma~\ref{lem:doob} and the orthogonality of martingale differences,
we have
\[
 \E\max_{0\le m\le M}\|\M_m\|_{L^2}^2
 \le4\E\|\M_M\|_{L^2}^2
 =4\sum_{n=0}^{M-1}\E\|R_3^n+R_4^n\|_{L^2}^2 .
\]
Hence, by Lemmas~\ref{lem:R3} and~\ref{lem:R4},
\begin{equation}\label{eq:mart}
 \E\max_{0\le m\le M}\|\M_m\|_{L^2}^2
 \le8\sum_{n=0}^{M-1}\big(\E\|R_3^n\|_{L^2}^2+\E\|R_4^n\|_{L^2}^2\big)
 \lesssim (h+N^{-s})^2 .
\end{equation}

We now return to \eqref{eq:globalerr}. Taking the maximum over
$0\le j\le m$, we obtain
\[
 \max_{0\le j\le m}\|e_j\|_{L^2}
 \le C(h+N^{-s})+\max_{0\le j\le M}\|\M_j\|_{L^2}
 +Ch\sum_{n=0}^{m-1}\max_{0\le j\le n}\|e_j\|_{L^2}.
\]
The discrete Gronwall inequality then gives
\[
 \max_{0\le m\le M}\|e_m\|_{L^2}
 \le e^{CT}\left(C(h+N^{-s})+\max_{0\le m\le M}\|\M_m\|_{L^2}\right).
\]
Squaring both sides, taking expectations and using \eqref{eq:mart}, we obtain
\[
 \E\max_{0\le m\le M}\|e_m\|_{L^2}^2
 \lesssim (h+N^{-s})^2+\E\max_{0\le m\le M}\|\M_m\|_{L^2}^2
 \lesssim (h+N^{-s})^2 .
\]
Since $\|u(t_m)-u_N^m\|_{L^2}=\|e_m\|_{L^2}$, taking square roots yields
\[
 \left(\E\max_{0\le m\le M}\|u(t_m)-u_N^m\|_{L^2}^2\right)^{1/2}
 \le C(h+N^{-s}) .
\]
\nopagebreak[4]This completes the proof of Theorem~\ref{thm:main}.\qed

\section{Numerical experiments}\label{sec:numerical-experiments}

We apply the proposed method \eqref{eq:step} to the cubic NLS with white-noise
dispersion. In all three examples, we take
\(\lambda=1\), \(T=1/4\) and \(h=T/M\).
We compare the proposed method with the randomized exponential
integrator (REI) of Hofmanov\'a, Kn\"oller and Schratz~\cite{HKS},
the Lie splitting scheme~\cite{CHLZ},
and the stochastic dispersion low-regularity integrator (SDLRI) of Cui and
Maierhofer~\cite{CM}.
For SDLRI, we approximate the Brownian motion by piecewise linear
interpolation with step size \(h/q\).

For each example and each Brownian path, we compute
a single reference solution using the proposed method
\eqref{eq:step} with a finer time step and a larger Fourier cutoff.
We use the same Brownian path and reference solution
for all methods and all tested pairs of \(h\) and \(N\).
We sample the Brownian motion jointly at all time
grid points and at the random times used for quadrature.
We use Brownian bridges whenever additional nodes are
inserted into an existing path.

To estimate the expectation in \eqref{eq:main}, we draw \(L=32\) independent
samples of the Brownian motion and the random quadrature times.
For the proposed method \eqref{eq:step}, these times comprise
the common time \(\eta_n\) and the \(m_k\) additional times
\(\eta_{n,k,\ell}\) for each pair of nonzero modes
\(\{k,-k\}\), where \(m_k\) is defined in \eqref{eq:mk}.
Let \(u_{N,r}^n\) and \(u_r^{\mathrm{ref}}(t_n)\) denote the numerical
and reference solutions for sample \(r\). We approximate the
left-hand side of \eqref{eq:main} by \(E_{N,h}\), where
\[
 E_{N,h}^{2}
 = \frac{1}{L}\sum_{r=1}^{L}\,
 \max_{0\le n\le M}\,
 \bigl\|u_{N,r}^n-u_r^{\mathrm{ref}}(t_n)\bigr\|_{L^2(\mathbb T^d)}^2.
\]

\medskip
\noindent\textbf{Example 1.} We consider the initial datum
\[
 u_0(x)=1+\frac12\sum_{j\ge0}a_j\frac{e^{\mathrm i k_j x}}{k_j},
 \qquad k_j=4\cdot 2^j,\qquad a_j=\frac{4}{4+j}.
\]
By orthogonality, we can prove \(u_0\in H^1(\mathbb T)\) but \(u_0\notin H^{1+\eta}(\mathbb T)\) for any \(\eta>0\) as follows.
\[
 \|u_0\|_{H^{1+\eta}}^2
 =1+\frac14\sum_{j\ge0}a_j^2
 \frac{(1+k_j^2)^{1+\eta}}{k_j^2}
 \sim_{\eta} \sum_{j\ge0}\frac{2^{2\eta j}}{(4+j)^2},
 \qquad \eta\ge0.
\]

We take \(M=2^j\) for \(7\le j\le12\), \(N=4M\) and
\(N^{\mathrm{ref}}=3\cdot 2^{13}\). For SDLRI we use \(q=1\) and \(q=64\).
We time only sampling and time stepping,
averaging the CPU time per path over three single-core runs.

\begingroup
\setlength{\intextsep}{6pt}
\setlength{\abovecaptionskip}{5pt}
\begin{figure}[!htbp]
 \centering
 \includegraphics[width=.83\linewidth]{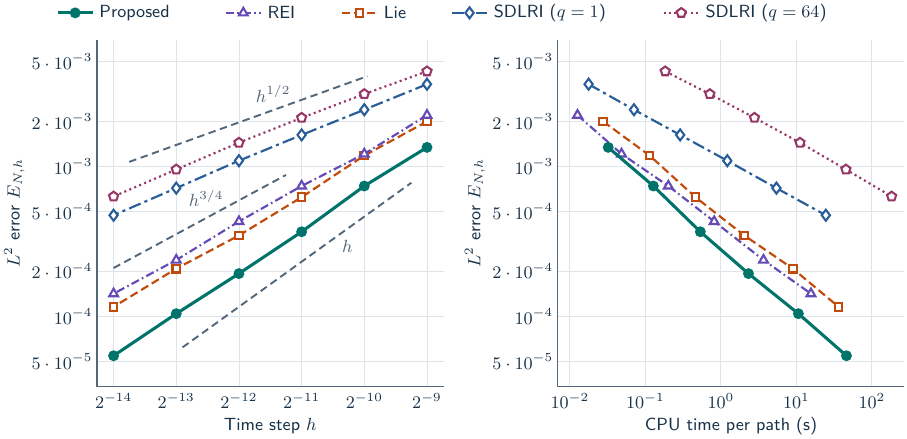}
 \caption{Example 1. Error versus \(h\) and CPU time per path.}
 \label{fig:wn-one}
\end{figure}
\endgroup

Figure~\ref{fig:wn-one} shows that the proposed method achieves
approximately first-order convergence and gives the smallest error
on all six grids. The convergence rates are close to
\(3/4\) for the randomized exponential integrator and Lie splitting,
and to \(1/2\) for SDLRI with both \(q=1\) and \(q=64\).
The CPU times in the right panel indicate that the proposed method
is the most efficient at higher accuracies.

\medskip
\noindent\textbf{Example 2.} We extend the initial datum of Example~1
to two dimensions by placing waves of equal amplitude along the
two coordinate axes. With the same \(a_j\) as in Example~1, we set
\[
 u_0(x)=1+\frac{1}{2\sqrt{2}}\sum_{j\ge0}a_j
 \frac{e^{\mathrm i k_j x_1}+e^{\mathrm i k_j x_2}}{k_j^s},
 \qquad k_j=8\cdot 2^j,\qquad s=1.1.
\]
As in Example~1, \(u_0\) belongs to \(H^s(\mathbb T^2)\) and to no
\(H^{s+\eta}(\mathbb T^2)\) with \(\eta>0\).

We balance the two terms in \eqref{eq:main} by choosing \(N^{-s}\) close to \(h\).
For \(h=2^{-j}\), \(8\le j\le13\), we round \(h^{-1/s}\) to the nearest
multiple of eight, since the Fourier modes lie in \(8\mathbb Z^2\).
We use \(N^{\mathrm{ref}}=2^{12}\) for the reference solution.
For SDLRI, we take \(q=4\).
We measure the CPU time for sampling and time stepping on a single core.

\begingroup
\setlength{\intextsep}{6pt}
\setlength{\abovecaptionskip}{5pt}
\begin{figure}[!htbp]
 \centering
 \includegraphics[width=.83\linewidth]{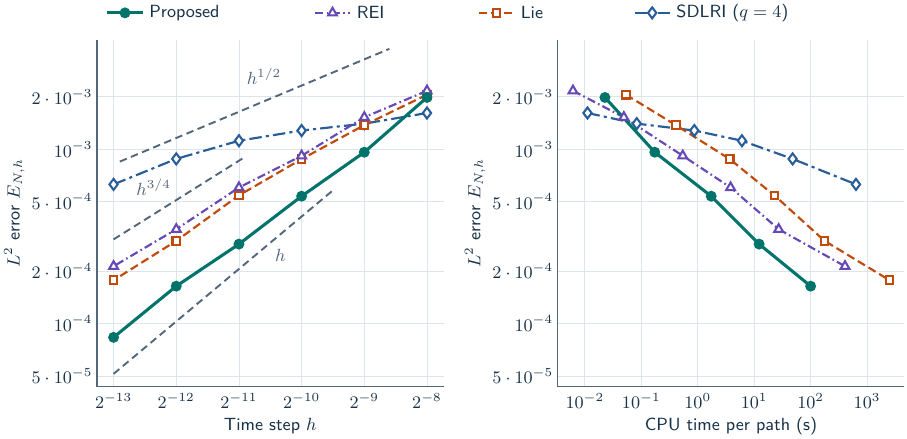}
 \caption{Example 2. Error versus \(h\) and CPU time per path.}
 \label{fig:wn-two}
\end{figure}
\endgroup

In Figure~\ref{fig:wn-two}, the proposed method again exhibits
approximately first-order convergence and gives the smallest error
on the five finest grids. The errors of the randomized exponential
integrator and Lie splitting follow the \(h^{3/4}\) reference line
closely on the finer grids. For SDLRI, the observed order is well
below \(1/2\) on the coarser grids and reaches nearly \(1/2\) on
the last refinement.
The right panel shows an efficiency advantage for the
proposed method at higher accuracies.


%

\medskip
\noindent\textbf{Example 3.} We superpose a smooth localized wave packet
and a rough perturbation in \(H^{1.1}(\mathbb T^2)\) on a constant background. With
\(a_j=4/(4+j)\) as in Example~1, we set
\[
 u_0(x)=\frac12+\frac1{10}
 \exp\!\left(-\frac{2-\cos x_1-\cos x_2}{\rho^2}\right)
 +\frac{1}{4\sqrt{2}}\sum_{j\ge0}a_j
 \frac{e^{\mathrm i k_jx_1}+e^{\mathrm i k_jx_2}}{k_j^s},
 \quad k_j=4\cdot2^j,\quad s=1.1,
\]
where \(\rho=0.28\).
As in Example~2, \(u_0\in H^s(\mathbb T^2)\)
but \(u_0\notin H^{s+\eta}(\mathbb T^2)\) for any \(\eta>0\).

\begingroup
\setlength{\intextsep}{6pt}
\setlength{\abovecaptionskip}{5pt}
\begin{figure}[!htbp]
 \centering
 \includegraphics[width=\linewidth,trim=0 20bp 0 10bp,clip]{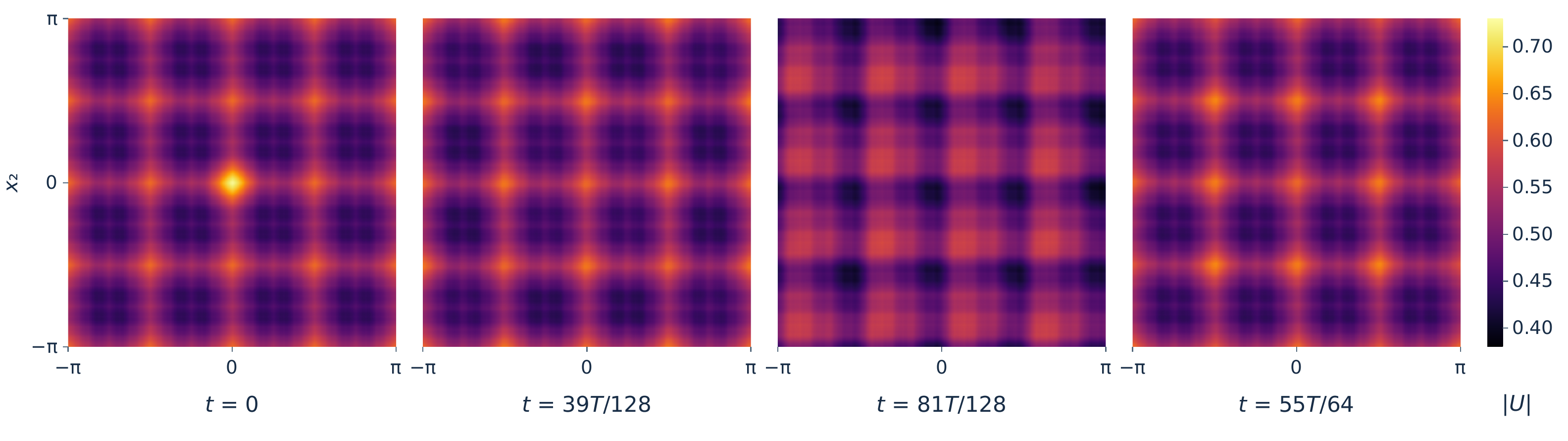}
 \caption{Example 3. Modulus of the numerical solution computed by the
 proposed method on path~16 with \(N=536\) and \(h=2^{-9}\).
 All four panels share the same colour scale.}
 \label{fig:wn-packet}
\end{figure}
\endgroup

We take \(M=8,16,32,64,128\) and \(N=48,88,160,296,536\),
respectively, so that \(N^{-s}\) is close to \(h/2\).
We use \(N^{\mathrm{ref}}=768\) for the reference solution and
\(q=4\) for SDLRI. We average the CPU time per path for sampling
and time stepping over four single-core runs.

Since the linear propagator is \(S(B_t)\), we look for fractional
Talbot patterns at times when \(B_t\) is close to a rational multiple
of \(2\pi\) with a small denominator. Among the 32 Brownian paths,
we select one along which \(B_t\) successively approaches \(\pi/8\),
\(\pi/6\) and \(\pi/4\).
Figure~\ref{fig:wn-packet} shows that the prominent central peak
in the initial datum is no longer visible at \(81T/128\).
At \(55T/64\) the peaks form a regular array
reminiscent of the fractional Talbot effect.

Figure~\ref{fig:wn-mixed} shows that the error of the proposed method
closely follows the first-order reference line and is the smallest
on the four finest grids. Over the five grids, the randomized
exponential integrator and Lie splitting exhibit orders slightly
above \(3/4\), while the observed order for SDLRI is close to \(1/2\).
For comparable errors on the finer grids, the proposed method is
competitive with the randomized exponential integrator and uses
less CPU time per path than Lie splitting and SDLRI.

\begingroup
\setlength{\intextsep}{6pt}
\setlength{\abovecaptionskip}{5pt}
\begin{figure}[!htbp]
 \centering
 \includegraphics[width=.83\linewidth]{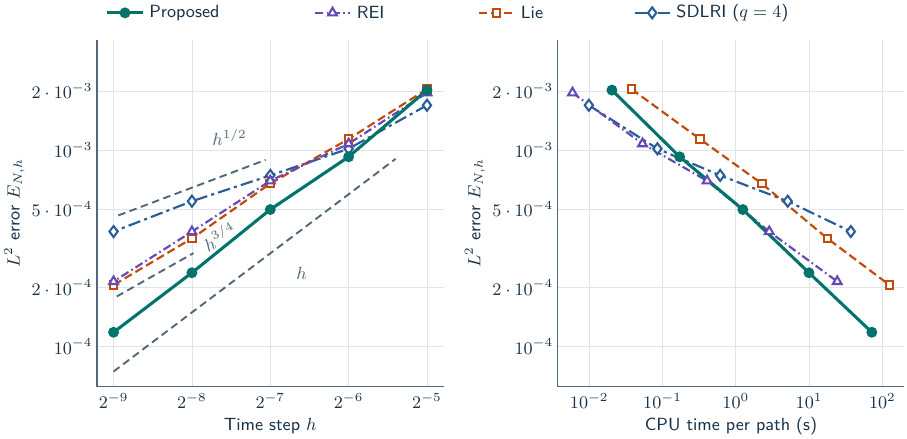}
 \caption{Example 3. Error versus \(h\) and CPU time per path.}
 \label{fig:wn-mixed}
\end{figure}
\endgroup

\section{Conclusion}\label{sec:conclusion}

We have established first-order strong convergence in time of an explicit,
fully discrete randomized integrator for the cubic NLS with white-noise
dispersion on $\T^d$. For deterministic initial data in $H^s(\T^d)$,
with $s=1$ in one dimension and $s>d/2$ in higher dimensions, the root
mean square of the maximum $L^2$ error on the time grid is bounded by
$C(h+N^{-s})$ on a short deterministic time interval, without any coupling
condition between $h$ and $N$.

For $s<2$, we use frequency-dependent randomized quadrature to control
the contribution of the isolated exponential. The total number of
Brownian path evaluations per step remains $O(N^d)$, and the
computational cost per step is $O(N^d\log(2+N))$. The proof combines
martingale estimates for the accumulated quadrature errors with
fourth-moment estimates for the gradient.
The numerical results are consistent with the predicted first-order
convergence in time.

\section*{Acknowledgements}
\pdfbookmark[1]{Acknowledgements}{acknowledgements}
B.~Li is supported by the National Natural Science Foundation of China
(Grant No.~12401308) and the Natural Science Foundation of Sichuan
Province (Grant No.~\mbox{2026NSFSC0749}). Y.~Wu is supported by the National
Natural Science Foundation of China (Grant No.~12494544).

\Needspace*{5\baselineskip}
\phantomsection
\pdfbookmark[1]{References}{refsec}

\begingroup
\small
\newcommand{\AuthorAddress}[3]{%
  \par\bigskip
  \noindent\textsc{#1:}\enspace #2\par\nobreak
  \noindent\hspace*{1em}\textit{Email address:} \href{mailto:#3}{\texttt{#3}}\par}
\AuthorAddress{Bing Li}{School of Mathematical Sciences, Chengdu University
of Technology, Chengdu 610059, China.}{libing@cdut.edu.cn}
\AuthorAddress{Yifei Wu}{School of Mathematical Sciences, Nanjing Normal
University, Nanjing, China.}{yerfmath@gmail.com}
\AuthorAddress{Fangyan Yao}{Department of Applied Mathematics, The Hong Kong
Polytechnic University, Hong Kong.}{fangyan.yao@polyu.edu.hk}
\endgroup

\end{document}